%% file: main.tex
\documentclass[11pt]{article}
\usepackage[margin=1in]{geometry}
\usepackage{times}
\usepackage[round,authoryear]{natbib}
\usepackage{authblk}

\usepackage{amsmath,amssymb,amsthm,mathtools,bm,booktabs,microtype,graphicx,xcolor,hyperref,cleveref,tikz}
\usetikzlibrary{arrows.meta,positioning}
\hypersetup{hidelinks}
\newtheorem{theorem}{Theorem}[section]
\newtheorem{proposition}[theorem]{Proposition}
\newtheorem{lemma}[theorem]{Lemma}
\newtheorem{corollary}[theorem]{Corollary}
\theoremstyle{definition}\newtheorem{assumption}[theorem]{Assumption}
\newcommand{\C}{\mathbb C}\newcommand{\R}{\mathbb R}
\newcommand{\U}{\mathcal U}\newcommand{\M}{\mathcal M}
\newcommand{\Ostar}{\mathcal O_\star}\newcommand{\Xstar}{\mathcal X_\star}
\newcommand{\norm}[1]{\left\lVert#1\right\rVert}\newcommand{\dist}{\operatorname{dist}}
\newcommand{\ip}[2]{\langle#1,#2\rangle_{\R}}
\numberwithin{equation}{section}
\title{Geometry Determines Local Acceleration in Griffin--Lim Phase Retrieval}
\author[1,2,4,*]{Binh T. Nguyen}
\author[1,2,4]{Khoa D. Nguyen}
\author[1,3,4]{Thai Bao Huynh}
\affil[1]{AISIA Research Lab, Ho Chi Minh City, Vietnam}
\affil[2]{University of Science, Ho Chi Minh City, Vietnam}
\affil[3]{University of Information Technology, Ho Chi Minh City, Vietnam}
\affil[4]{Vietnam National University, Ho Chi Minh City, Vietnam}
\affil[ ]{\texttt{ngtbinh@hcmus.edu.vn}, \texttt{ndkhoa.vietnam@gmail.com}, \texttt{23520105@gm.uit.edu.vn}}
\affil[*]{Corresponding author: \texttt{ngtbinh@hcmus.edu.vn}}
\date{}
\begin{document}
\maketitle
\begin{abstract}
Acceleration in Griffin--Lim phase retrieval is commonly tuned heuristically, despite substantial instance-to-instance variation in local geometry. We show that this geometry determines the local acceleration problem. At a regular feasible solution, the Griffin--Lim Jacobian is self-adjoint positive semidefinite, with eigenvalues equal to the squared cosines of the principal angles between the signal-consistency subspace and the tangent space of the magnitude manifold. This geometry--spectrum correspondence turns local acceleration into an explicit spectral design problem, and it forces an unavoidable radial zero mode, so the realizable transverse interval is $[0, L]$. For the three-parameter AGLA family, we derive the exact modal dynamics of the linearization and solve the resulting minimax spectral-radius problem in closed form. The solution is unique, and the geometry-optimal design achieves a strictly smaller worst-case local factor than optimally tuned FGLA, and hence GLA. When the local spectrum is unknown, however, acceleration becomes an information problem. We characterize exactly how inaccurate an estimated dominant edge may be while preserving this advantage. We show that passive trajectory observations cannot identify spectral directions they do not excite, and give conditions under which trajectory-based Ritz estimates recover the dominant spectral edge. A checkpoint safeguard yields local convergence of the resulting online method without requiring a consistent estimator, in exact arithmetic. Real-audio STFT experiments confirm the geometry--spectrum identity and finite-horizon oracle acceleration on 24 geometries, and reveal a complementary robustness--rate separation: under matched projection budgets, online adaptation improves joint convergence success over tuned NAGLA but not over adaptive restart, and trails both at equal wall-clock time; rollback improves success on difficult noisy initializations. Together, these results identify local geometry as the organizing principle for Griffin--Lim acceleration, characterize the spectral information available to passive adaptation, and separate geometry-optimal local acceleration from what can be realized online.
\end{abstract}

\section{Introduction}\label{sec:introduction}

Phase retrieval seeks to recover a signal from the magnitudes of its
measurements. In audio reconstruction from short-time Fourier transform
(STFT) magnitudes, a spectrogram must satisfy two constraints:
consistency with an underlying signal and agreement with the observed
magnitudes. The Griffin--Lim algorithm (GLA) alternates between these
constraints \citep{griffin1984signal}. Although simple and widely used,
GLA can converge slowly when the constraint sets are nearly tangent,
as successive projections produce only small corrections.

Fast Griffin--Lim (FGLA) introduces extrapolation along the previous
displacement, while accelerated Griffin--Lim (AGLA) adds a second
extrapolation and a relaxation parameter
\citep{perraudin2013fast,nenov2024agla}.
The effectiveness of these parameters depends on the local geometry
of the reconstruction problem. This motivates our central question:
given the geometry of a regular solution, what is the best local
convergence rate attainable within these algorithmic families, and
how accurately must that geometry be estimated to realize the
advantage? An exact answer provides a principled basis for parameter
selection and a benchmark for adaptive methods, distinct from their
ability to converge from arbitrary initializations.

\paragraph{Contributions.}
First, we characterize the realizable transverse spectrum of GLA,
identifying an unavoidable zero eigenvalue. This structural restriction
leads to a unique exact one-edge minimax design for stationary AGLA,
with a strictly smaller worst-case local root factor than optimally
tuned FGLA (Sections~\ref{sec:geometry}--\ref{sec:minimax}).
Second, we derive the exact spectral-estimation tolerance that
preserves this acceleration advantage, quantify Ritz estimation error,
and establish local convergence of the checkpoint-safeguarded Online
policy without requiring estimator consistency, under exact sufficient
decrease (Sections~\ref{sec:passive}--\ref{sec:online}).
Third, we separate oracle acceleration from adaptive execution through
independent spectral calculations, controlled modal experiments, and
paired comparisons under matched computational budgets.
These experiments validate the local-rate predictions and identify
the robustness benefits and computational costs of safeguarding and
spectral adaptation (Section~\ref{sec:experiments}).
The general interval design also extends to smooth fixed-point maps
with self-adjoint positive semidefinite (PSD) derivatives
(Appendix~\ref{app:general}).

\paragraph{Related work.}
Alternating projections underpin classical phase-retrieval methods
\citep{gerchberg1972practical,fienup1982phase,griffin1984signal}.
Their local convergence is governed by tangent-space angles
\citep{lewis2008alternating,lewis2009local}, and complementary spectral
structure has been identified in phase retrieval
\citep{chen2018coded}.
FGLA and AGLA exploit inertia and relaxation
\citep{perraudin2013fast,nenov2024agla}, with related convergence
analyses in \citet{mezza2026fgla,cicognani2026gradient} and the
Nesterov-accelerated variant NAGLA introduced by
\citet{cicognani2026gradient}.
Acceleration under Gaussian measurements
\citep{maunu2024gaussian} concerns a different measurement regime,
while polynomial acceleration near fixed-point manifolds
\citep{zheng2026polynomial} provides a broader framework.
Our analysis instead determines the exact optimum within stationary
nonnegative-inertia AGLA and characterizes its sensitivity to spectral
error; it does not assert optimality over all accelerated methods.
For adaptive parameter selection, we build on classical Rayleigh--Ritz
compression \citep{saad2011numerical} and established sufficient-decrease
and relative-error convergence principles
\citep{attouch2013convergence,ochs2014ipiano}.
Our contribution is to connect these tools through the exact AGLA
design, spectral-error tolerance, and checkpoint convergence analysis.
Finally, STFT injectivity and stability
\citep{grohs2022barriers,bartusel2023injectivity,alaifari2025multiwindow}
address distinct inverse-problem questions; our local analysis does not
require globally unique reconstruction.

\section{Problem setup and algorithms}\label{sec:setup}

Let $T:\C^d\to\C^M$ be a full-column-rank analysis operator,
and let $s\in\R_+^M$ denote the measured magnitudes.
We view complex vector spaces as real Hilbert spaces with inner
product $\ip{x}{y}=\Re(x^*y)$, where $x^*$ denotes conjugate
transpose, and use Euclidean norms. The two constraint sets are
\[
 \U=\operatorname{range}(T),\qquad
 \M_s=\{c\in\C^M:|c_i|=s_i\ \forall i\}.
\]
For a set $A$, write
$\dist(c,A)=\inf_{a\in A}\norm{c-a}$.
The orthogonal consistency projector is $P_\U=TT^\dagger$,
where $T^\dagger$ is the Moore--Penrose pseudoinverse.
The magnitude projector is given componentwise by
$(P_{\M_s}c)_i=s_i c_i/|c_i|$ for $c_i\ne0$, with any nearest
magnitude point selected at a zero coordinate.
Starting from $t_0\in\U$, GLA iterates $t_{n+1}=G(t_n)$, where
\begin{equation}\label{eq:G}
G=P_\U P_{\M_s},\qquad
f(t)=\tfrac12\norm{|t|-s}^2
=\tfrac12\dist(t,\M_s)^2,\quad t\in\U.
\end{equation}
Here $|t|$ denotes componentwise magnitudes.
Whenever all coordinates of $t$ are nonzero, the gradient of $f$
restricted to $\U$ satisfies $\nabla_\U f(t)=t-G(t)$.
One call to $G$ consists of one magnitude projection and one
consistency projection.

\paragraph{Inertia and relaxation.}
The AGLA family augments GLA with a two-step state
$X=(t,t^-)\in\U\times\U$, where $t$ and $t^-$ are the current
and previous consistent iterates. Writing $\Delta=t-t^-$,
a step with parameters $\theta=(\alpha,\beta,\gamma)$ is
\begin{equation}\label{eq:update}
 c=t+\alpha\Delta,\quad d_\beta=t+\beta\Delta,\quad
 t^+=(1-\gamma)d_\beta+\gamma G(c),\qquad X^+=(t^+,t),
\end{equation}
with $\alpha,\beta\ge0$ and $\gamma>0$.
The inertial parameters $\alpha,\beta$ determine the two
extrapolates $c,d_\beta$, while $\gamma$ controls relaxation.
Both extrapolates are recomputed using the current parameters,
including at block boundaries.
GLA corresponds to $(\alpha,\beta,\gamma)=(0,0,1)$;
FGLA sets $\gamma=1$, rendering $\beta$ irrelevant.
Our contribution is not a new stationary iteration, but an exact
geometry-dependent parameter design and its Online realization
from observed query/image pairs $(c,G(c))$, with a checkpoint
safeguard controlling committed progress.

\paragraph{Local error and symmetry.}
If $c^\star\in\U\cap\M_s$ is feasible, global phase rotations
of $c^\star$ are also feasible. We study convergence to the orbit
$\Ostar=\{e^{i\phi}c^\star:\phi\in\R\}$ and, for the two-step
iteration, to the diagonal orbit
$\Xstar=\{(z,z):z\in\Ostar\}$.
Distances to $\Xstar$ use the product Euclidean norm on
$\U\times\U$, aligning both states with a \emph{common phase};
independent phase alignment would discard relative-phase momentum.
Our analysis requires only the following local regularity condition.

\begin{assumption}\label{ass:regular}
All $s_i>0$, $c^\star\in\U\cap\M_s$, and $\dim_\C\U\ge2$.
The real tangent space $V$ of $\M_s$ at $c^\star$ satisfies
\[
 V=T_{c^\star}\M_s
 =\{h\in\C^M:\Re(\overline{c_i^\star}h_i)=0\ \forall i\},
 \qquad
 \U\cap V=\operatorname{span}_{\R}\{ic^\star\}.
\]
\end{assumption}

\begin{figure}[t]
\centering
\begin{tikzpicture}[
 >=Stealth,
 node distance=5mm and 6mm,
 every node/.style={font=\small},
 box/.style={
   draw,rounded corners=2pt,align=center,
   minimum height=9mm,text width=31mm,inner sep=3pt
 },
 arr/.style={->,thick}
]
\node[box,fill=blue!5] (geo)
 {Local tangent\\ geometry};
\node[box,fill=blue!5,right=of geo] (spec)
 {Spectral interval\\ $[0,L]$};
\node[box,fill=blue!5,right=of spec] (oracle)
 {Exact AGLA\\ design};
\draw[arr] (geo)--(spec);
\draw[arr] (spec)--(oracle);

\node[box,below=9mm of geo,fill=green!5] (hist)
 {Committed\\ query history};
\node[box,right=of hist,fill=green!5] (ritz)
 {Ritz estimation\\ and synthesis $\ell$};
\node[box,right=of ritz,fill=green!5] (trial)
 {Candidate block\\ and merit check};
\draw[arr] (hist)--(ritz);
\draw[arr] (ritz)--(trial);
\draw[arr,dashed] (oracle)--(trial)
 node[midway,right,font=\scriptsize]{design};

\node[box,below=6mm of trial] (commit)
 {Accept or rollback\\ and GLA replay};
\draw[arr] (trial)--(commit);
\draw[arr] (commit.west)-| (hist.south);
\end{tikzpicture}
\caption{Oracle analysis (top) and Online realization (bottom).
The oracle uses the true dominant edge $L$; Online estimates it
from committed query/image pairs and synthesizes parameters
using $\ell$. The safeguard controls committed progress,
rather than guaranteeing spectral-estimation accuracy.}
\label{fig:overview}
\end{figure}
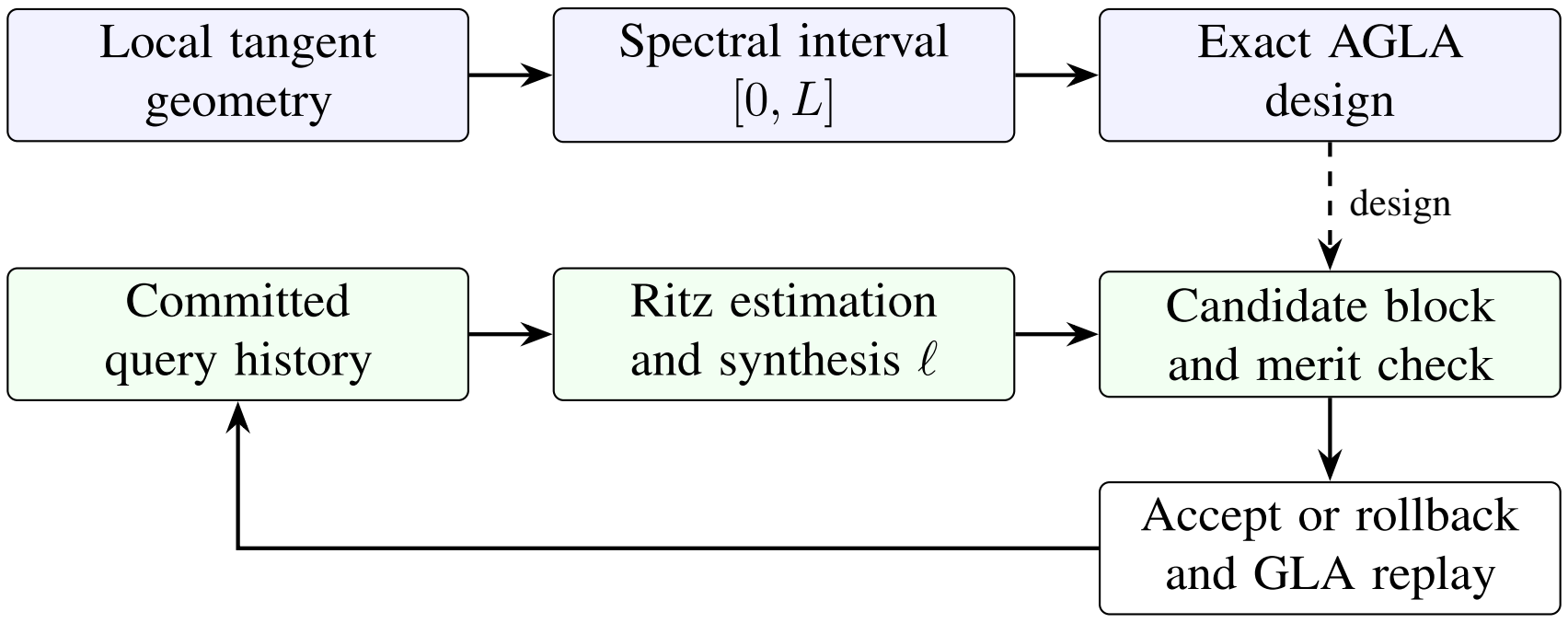

Local isolation modulo phase follows from this condition
(Appendix~\ref{app:geometry}).
Let $N=\{h\in\U:\ip{h}{ic^\star}=0\}$ denote the
transverse space, and let $L$ denote the largest eigenvalue of
$DG(c^\star)$ restricted to $N$.
Section~\ref{sec:geometry} establishes that this restriction is
well-defined and has spectral endpoints $0$ and $L<1$.
The oracle design uses $L$; Online instead uses an estimated
edge $\ell$ for parameter synthesis (Figure~\ref{fig:overview}).

\section{Geometry determines the local spectrum}\label{sec:geometry}
Let $J=DG(c^\star)|_\U$, where $DG(c^\star)$ denotes the real
derivative of $G$, and let $N=\U\cap(ic^\star)^{\perp_\R}$,
where $(ic^\star)^{\perp_\R}
=\{h:\Re((ic^\star)^*h)=0\}$ denotes the orthogonal complement
of $ic^\star$ under the real inner product.
The transverse space $N$ excludes the neutral phase direction
but retains all other directions of the original iteration,
including radial changes in amplitude.

\begin{theorem}
\label{thm:geo}
Under Assumption~\ref{ass:regular}, $J=P_\U P_V|_\U$,
where $P_V$ is the orthogonal projector onto $V$.
The operator $J$ is self-adjoint PSD, and satisfies
$0\preceq J\preceq I$. Its eigenvalues are the squared cosines
of the principal angles between the real subspaces $\U$ and $V$,
with additional zeros if $\dim_\R\U>\dim_\R V$. Moreover,
\[
 \ker(I-J)=\R ic^\star,\qquad \ker J=\R c^\star,
 \qquad J(ih)=i(I-J)h\quad(h\in\U).
\]
Consequently, the spectral endpoints on $N$ are
\begin{equation}\label{eq:edges}
 \lambda_-=0,\qquad
 \lambda_+=L:=\lambda_{\max}(J|_N)\in[1/2,1).
\end{equation}
\end{theorem}

\paragraph{Interpretation.}
The magnitude projection annihilates radial perturbations
to first order because $c^\star$ is orthogonal to $V$.
Thus, the original GLA spectrum has an unavoidable zero
lower edge: its transverse spectral width is exactly $L$
and cannot vary independently at fixed $L$.
The complementary eigenvalue pairs $\lambda,1-\lambda$
govern the remaining shape directions.
On the complex horizontal space
$W=\{h\in\U:(c^\star)^*h=0\}$, the spectral endpoints are
$1-L$ and $L$. The radial mode, however, remains part of
the original AGLA minimax problem.
The spectral gap $g=1-L$ quantifies local difficulty:
GLA has worst-case linearized local root factor $L$,
which approaches one as the constraint tangent spaces
become nearly tangent beyond the phase direction.

\section{Exact stationary acceleration and spectral tolerance}
\label{sec:minimax}

For an eigenvector $v$ of $J$ with eigenvalue $\lambda$, let $z_n$
denote the scalar perturbation along $v$. Linearizing
\eqref{eq:update} with fixed parameters gives
$z_{n+1}=A_\lambda z_n-C_\lambda z_{n-1}$, where
\begin{equation}\label{eq:coeff}
 A_\lambda=(1-\gamma)(1+\beta)+\gamma\lambda(1+\alpha),\quad
 C_\lambda=(1-\gamma)\beta+\gamma\lambda\alpha.
\end{equation}
The characteristic polynomial and companion matrix are
$p_\lambda(r)=r^2-A_\lambda r+C_\lambda$ and
$M_\lambda=\left(\begin{smallmatrix}
A_\lambda&-C_\lambda\\1&0
\end{smallmatrix}\right)$.
The spectral radius $\rho(M_\lambda)$ gives the worst-case
asymptotic root factor of this mode. For the phase mode
($\lambda=1$), $p_1(r)=(r-1)(r-C_1)$: quotienting by the common
phase removes the unit root but retains $C_1$.
A target radius $q>0$ is feasible on $[0,L]$ if and only if
the quadratic Jury conditions
\begin{equation}\label{eq:jury}
 |C_\lambda|\le q^2,\qquad
 q^2\pm q A_\lambda+C_\lambda\ge0
\end{equation}
hold at both endpoints, since the resulting inequalities are
affine in $\lambda$. As $0,L$ belong to the transverse spectrum,
its worst-case radius equals that over the enclosing interval.

\begin{theorem}\label{thm:minimax}
For $0<L<1$, the unique minimizer of
$\max_{\lambda\in[0,L]}\rho(M_\lambda)$ over the stationary family
$\alpha,\beta\ge0$, $\gamma>0$, is given by
\begin{align}
 q_0(L)&=\frac{3-L-\sqrt{(1-L)(9-L)}}2,\label{eq:q0}\\
 \beta^\star&=0,\qquad
 \gamma^\star=1+q_0,\qquad
 \alpha^\star=\frac{q_0}{3-q_0},\label{eq:opt}
\end{align}
where $q_0=q_0(L)$ is the optimal radius, unchanged by including
the secondary phase mode. Optimal FGLA attains
$q_F(L)=1-\sqrt{1-L}$ with $\alpha_F=q_F/(2-q_F)$, and
\begin{equation}\label{eq:hierarchy}
 q_0(L)<q_F(L)<L.
\end{equation}
\end{theorem}

\paragraph{Why the optimum takes this form.}
For a target radius $q<1$, the upper-edge Jury conditions require
$\gamma\ge(1-q)^2/(1-L)$, while the radial mode imposes
$\gamma\le1+q$ when $\gamma>1$.
These constraints balance at the optimum, giving
$p_0(r)=r(r+q_0)$ and $p_L(r)=(r-q_0)^2$.
The resulting design achieves the exact minimax factor without
a second inertial term ($\beta=0$).
Appendix~\ref{app:minimax} establishes optimality and uniqueness.

\paragraph{What a local rate means.}
At a regular solution, a fixed design with quotient spectral
radius $Q<1$ converges locally, with
$\limsup_{n\to\infty}\dist(X_n,\Xstar)^{1/n}\le Q$.
Repeated roots can introduce $nq^n$ prefactors, so finite-window
slopes need not recover the spectral radius.
Nor does a minimax improvement imply pointwise dominance:
with zero initial momentum, the dominant-mode error follows
$z_n=[1+n(1-q)]q^nz_0$ for either oracle design, with a strictly
increasing error factor in $q$ for $n\ge1$.
In contrast, GLA eliminates a sufficiently small purely radial
perturbation in one step, whereas optimal AGLA retains the
radial factor $-q_0$ (Appendix~\ref{app:minimax}).

\subsection{How accurate must the spectral estimate be?}
\label{sec:tolerance}

Online synthesizes \eqref{eq:opt} using an estimated edge
$\ell\in[0,1)$ in place of the true edge $L$.
Set $u=q_0(\ell)$, with $q_0(0)=0$, and define
$d_u=u(1+u)/(3-u)$ and $h(u)=u(3-u)/(1+u)$, so $\ell=h(u)$.
The resulting modal coefficients are
$A_\lambda=-u+(1+u+d_u)\lambda$ and $C_\lambda=d_u\lambda$.

\begin{theorem}\label{thm:tolerance}
Every frozen one-edge design with $\ell\in[0,1)$ is locally
convergent modulo phase, with exact linearized quotient radius
\[
 R(L,u)=\max\{u,\rho(M_L(u))\}<1,
\]
where $M_L(u)$ denotes the upper-edge companion matrix for the
synthesized design.
If $\ell\ge L$, then $R=u$; if $0<\ell<L$, then $u<R<L$,
with $R$ the larger positive root of $p_L$; and $R(L,0)=L$.
Let $t_F=q_F(L)$ and
\[
 u_-(L)=
 \frac{\sqrt{(5-3t_F)^2+12t_F}-(5-3t_F)}2.
\]
Then $R(L,u)<q_F(L)$ if and only if
\begin{equation}\label{eq:tolerance}
 h(u_-(L))<\ell<h(t_F).
\end{equation}
\end{theorem}

Theorem~\ref{thm:tolerance} separates stability from acceleration.
Underestimation leaves the dominant mode as the bottleneck;
overestimation makes radial oscillations limiting.
As $g=1-L\downarrow0$, the exact lower and upper bounds on the
estimated-gap ratio $(1-\ell)/g$ approach $1/2$ and $9/8$,
respectively (Appendix~\ref{app:tolerance}).
Preserving acceleration therefore requires accuracy relative
to the spectral gap, not merely to the eigenvalue.
For example, at $L=0.99$, the admissible interval is approximately
$(0.98877,0.99474)$.

\paragraph{Switching and dwell time.}
Theorem~\ref{thm:tolerance} concerns frozen parameters.
Products of changing companion matrices need not inherit
their individual spectral-radius bounds.
At $L=0.9$, for example, the synthesized parameters
$u_1=0.5812$ and $u_2=0.6837$ each yield a radius below
$q_F\approx0.6838$, yet alternating eight-step blocks gives
a root factor of approximately $0.6869$
(Proposition~\ref{prop:switch}).
Sufficiently long dwell times recover uniform acceleration
on compact subsets of \eqref{eq:tolerance}
(Appendix~\ref{app:switch}).
However, the practical choice $K=8$ alone does not guarantee
this property. Section~\ref{sec:online} instead establishes
safeguarded local convergence and conditional acceleration
under adaptive parameter updates.

\section{What can a passive trajectory learn?}\label{sec:passive}

We estimate the dominant edge without forming the Jacobian.
For consecutive phase-aligned query/image pairs $(c_j,G(c_j))$,
using the same rotation within each pair, define the real secants
$s_j=c_j-c_{j-1}$ and $y_j=G(c_j)-G(c_{j-1})$.
Let $S,Y$ stack these columns in real coordinates, so
$Y=JS+E$, where $E$ is the secant-action residual.
A truncated singular value decomposition (SVD)
$S\approx U_s\Sigma V_s^\top$, retaining positive singular values,
gives the symmetric Ritz approximation
\begin{equation}\label{eq:ritz}
 \widehat J_s=\operatorname{sym}(U_s^\top Y V_s\Sigma^{-1}),
 \qquad \widehat L=\lambda_{\max}(\widehat J_s),
\end{equation}
where $\operatorname{sym}(A)=(A+A^\top)/2$.
This approximates the Rayleigh--Ritz compression of $J$ onto the
observed real subspace; truncation avoids inverting discarded
small singular values.

Passive observations cannot generally identify unexcited
eigenvalues: two PSD contractions may agree on the observed
subspace yet differ on its orthogonal complement.
This obstruction concerns the abstract PSD-contraction class,
not recovery given a known fixed STFT operator.
Accurate local actions and sufficient excitation are central
to consistency; proximity to the solution orbit alone does not
exclude phase contamination.

\begin{theorem}\label{thm:ritz}
Let $Q=U_s$ have orthonormal retained columns,
$P=QQ^\top$, $e=ic^\star/\norm{c^\star}$, and $v\in N$
be a unit eigenvector of $J$ with eigenvalue $L$.
Define
$\eta=\norm{Pe}$,
$\xi=\norm{(I-P)v}$, and
$\epsilon=\norm{EV_s\Sigma^{-1}}_2$,
where $\norm{\cdot}_2$ denotes the matrix spectral norm.
Then,
\begin{equation}\label{eq:ritzbound}
 L(1-\xi^2)-\epsilon
 \le\widehat L
 \le L+(1-L)\eta^2+\epsilon.
\end{equation}
In particular, $\eta,\xi,\epsilon\to0$ imply
$\widehat L\to L$, without requiring a limiting invariant
secant subspace.
\end{theorem}

The bound follows from Rayleigh quotients and Weyl's inequality
(Appendix~\ref{app:ritz}).
Here $\eta$ measures phase leakage, $\xi$ the lack of dominant-mode
excitation, and $\epsilon$ the conditioned action error:
small residuals alone do not ensure accuracy if retained singular
values collapse.
Online uses phase alignment but does not explicitly project out
the unknown true phase direction.
Thus, the theorem gives sufficient conditions for consistency,
not an unconditional guarantee.
The raw estimate $\widehat L$ is converted into the synthesis
edge $\ell$ by the policy in Section~\ref{sec:online}.

\section{Online geometry-adaptive acceleration}\label{sec:online}

\subsection{The implemented block policy}
Online begins with 12 GLA steps, then proposes blocks of $K=8$
AGLA steps using the three most recent secants from committed
queries. Each query/image pair is jointly aligned to the preceding
stored query. The real SVD retains singular values exceeding
$10^{-9}$ times the largest and rejects estimates with retained
condition number above $10^{10}$. A running maximum of finite Ritz
estimates is maintained and clipped to $[10^{-8},1-10^{-8}]$,
yielding the synthesis edge $\ell$ in \eqref{eq:opt}.
Before the first valid estimate, Online uses GLA.
The envelope is a stability-oriented heuristic, not a certified
upper bound for $L$; an early overestimate can persist.

For a candidate block with iterates $t_0,\ldots,t_K$, define
\begin{equation}\label{eq:merit}
 \Phi(X)=f(t)+\tfrac\kappa2\norm{t-t^-}^2,\qquad
 D^2=\sum_{j=1}^K\norm{t_j-t_{j-1}}^2.
\end{equation}
Here $\Phi$ is the checkpoint merit, $\kappa$ weights the inertial
displacement, and $D^2$ measures the cumulative squared steps.
The candidate is accepted if
$\Phi(X_{\rm end})+aD^2\le\Phi(X_{\rm start})$,
where $a>0$ controls sufficient decrease.
Otherwise, Online restores the initial pair and commits $K$ GLA
steps. Only committed query/image pairs enter the history.
We use $\kappa=0.25$ and $a=10^{-4}$.
The implementation permits additive slack
$10^{-14}\max(1,|\Phi(X_{\rm start})|)$ and evaluates a diagnostic
gradient with one extra $G$ call.
An accepted block thus costs $K+1$ calls, and a rejected trial
followed by replay costs $2K+1$ (nine and 17 for $K=8$).
Appendix~\ref{app:protocol} specifies the complete protocol.

\subsection{Local convergence without estimator consistency}
The safeguard separates acceleration from convergence.
GLA replay satisfies exact sufficient decrease because orthogonal
projection gives
$f(t)-f(G(t))\ge\norm{t-G(t)}^2/2$.
Near a regular solution, geometry also provides a local error bound
and the Polyak--\L{}ojasiewicz (PL) inequality
$\norm{\nabla_\U f(t)}^2\ge gf(t)$, where $g=1-L$.
Together, these properties yield an estimator-independent
convergence guarantee.

\begin{theorem}\label{thm:safe}
Under Assumption~\ref{ass:regular}, consider recomputed-state
one-edge candidates with $\ell\in[0,1)$, exact checkpoint
sufficient decrease, and GLA replay on rejection.
Let $0<\kappa<1$, $0<a\le(1-\kappa)/2$, and
$2\le K\le K_{\max}<\infty$.
There is an explicit invariant neighborhood of $\Xstar$
(Appendix~\ref{app:safe}) from which every initial pair converges
to a diagonal pair $(c,c)$ with $c\in\Ostar$, independently of
the estimator and parameter switching.
Writing $X_k$ for the $k$th committed checkpoint state,
\begin{equation}\label{eq:contraction}
 \Phi(X_{k+1})\le\vartheta_g\Phi(X_k),\qquad
 \vartheta_g=\frac{5/g+\kappa/2}{5/g+\kappa/2+a}<1.
\end{equation}
Consequently, $\dist(X_k,\Xstar)$ converges R-linearly,
with an upper bound proportional to $\vartheta_g^{k/2}$.
Neither estimator consistency nor eventual elimination of
fallback is required.
\end{theorem}

\paragraph{Scope.}
Theorem~\ref{thm:safe} is local and assumes exact sufficient
decrease; it does not establish global convergence or comparative
basin enlargement. The explicit invariant neighborhood is
conservative. A true additive acceptance slack $\epsilon_k$
yields $\Phi_{k+1}\le\vartheta_g(\Phi_k+\epsilon_k)$ within
the tube, where $\Phi_k=\Phi(X_k)$.
Sufficiently small slack preserves invariance, while fixed slack
can yield a residual floor. The implemented tolerance does not
certify all floating-point errors.
The theorem concerns full blocks; a final shorter block remains
trapped under exact descent (Appendix~\ref{app:safe}).

\subsection{Conditional adaptive acceleration and finite-budget success}
Once initialized, the clipped running envelope produces a
nondecreasing sequence of synthesis edges converging to some
$\ell_\infty$, not necessarily $L$.
For a convergent local trajectory with eventually only candidate
blocks, the asymptotic per-step root-rate upper bound is
$R(L,q_0(\ell_\infty))$.
More generally, if $\ell_\infty$ satisfies \eqref{eq:tolerance},
a sufficiently small asymptotic density of committed GLA blocks
preserves strict acceleration. Zero density with
$\ell_\infty=L$ recovers the optimal upper bound $q_0(L)$.
Appendix~\ref{app:switch} establishes these conditions and
accounts for additional projection calls.
Moreover, a fixed positive descent threshold can reject an
optimal oracle block on near-degenerate radial trajectories
(Appendix~\ref{app:safe}).
Accurate spectral information alone therefore does not guarantee
accelerated execution.

Theorem~\ref{thm:safe} also yields a finite-budget success
certificate after local entry. For positive absolute orbit and
magnitude targets $\varepsilon_o,\varepsilon_m$, respectively,
the committed iterate satisfies
$\dist(t,\Ostar)\le\varepsilon_o$ and
$\norm{|t|-s}\le\varepsilon_m$ whenever
$\Phi\le\min(g\varepsilon_o^2/4,\varepsilon_m^2/2)$.
The required number of post-entry blocks grows logarithmically
with the entry-to-target merit ratio, with denominator
$-\log\vartheta_g$ (Appendix~\ref{app:safe}).
This certificate controls progress after entry, not the time
required to enter the invariant neighborhood.
We therefore evaluate oracle acceleration, adaptive execution,
and finite-budget success separately.

\section{Experiments}\label{sec:experiments}
We use traceable experiments on MUSAN \citep{musan2015} with
4,096-sample signals and full-complex periodic STFTs:
Gaussian (256/32) and Hann (512/128) window/hop profiles.
Twelve manifest-locked audio files (four each of music, noise,
and speech) form a historical replay population, not an untouched
test set. We examine (i) geometry and modal predictions,
(ii) spectral adaptation and safeguarding, and (iii) joint success
under matched computational budgets.
All primary results use the audited ledgers in
Appendix~\ref{app:protocol}.
Define the normalized orbit and magnitude errors
$e(t)=\dist(t,\Ostar)/\norm{c^\star}$ and
$r_{\rm mag}(t)=\norm{|t|-s}/\norm{s}$, and the normalized
common-phase pair error
$e_X=\dist(X,\Xstar)/(\sqrt{2}\norm{c^\star})$.

\subsection{Geometry and oracle local dynamics}
\begin{figure}[!t]
\centering
\includegraphics[width=0.72\linewidth]{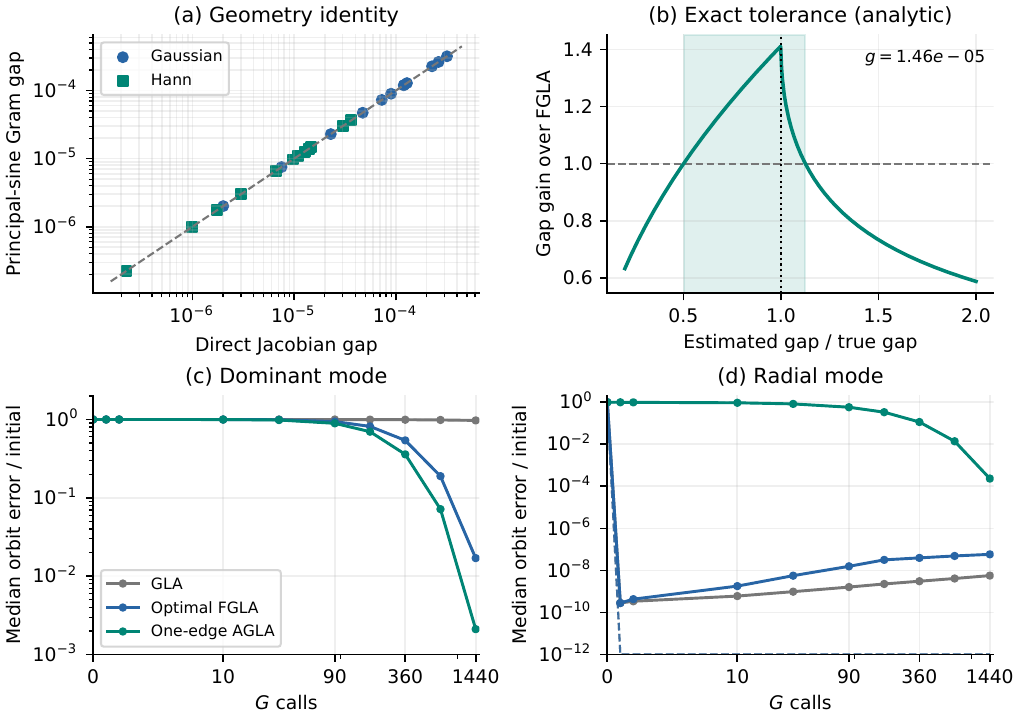}
\caption{(a) Independent Jacobian and principal-sine Gram gaps
on 24 real-audio STFT geometries.
(b) Analytical gap gain $(1-R)/(1-q_F)$ at the measured gap
nearest the sample median; shading marks the exact acceleration
region.
(c,d) Median relative orbit errors $e(t_n)/e(t_0)$ for dominant
and radial perturbations of size $10^{-6}$ with zero initial
momentum. Solid lines/markers: measurements; dashed lines:
analytical predictions. The radial display floor $10^{-12}$
is not a success threshold.}
\label{fig:geometrylocal}
\end{figure}

\paragraph{Numerical geometry.}
We compute the dominant edge $L_J$ by phase/radial-deflated
Jacobian eigensolving and the gap $g_{\rm angle}$ independently
by principal-sine Gram computation on the horizontal space $W$.
The exact identity $g_{\rm angle}=1-L_J$ holds over three decades
of measured gaps (Figure~\ref{fig:geometrylocal}), with maximum
relative discrepancy $3.08\times10^{-7}$.
A separate CPU replication on the same geometries yields
$3.53\times10^{-7}$, with cross-run disagreement below
$4.50\times10^{-8}$ relative to the gap.
The maximum radial residual $\norm{Jc^\star}$ is
$1.57\times10^{-16}$, supporting Theorem~\ref{thm:geo}.
These are numerical diagnostics, not rigorous eigenvalue
certificates. They replace the historical spectral comparison,
whose flagged cases lack exact reconstruction metadata.

\paragraph{Controlled finite-horizon acceleration.}
Using numerical oracle spectra and zero initial momentum,
we initialize along dominant and radial modes.
For perturbations of size $10^{-6}$, one-edge AGLA attains
smaller dominant-mode orbit error than optimal FGLA on all
24 geometries at each of nine checkpoints.
Up to 360 calls, its maximum relative two-step prediction
error is $3.10\times10^{-6}$ (504 checks across GLA, FGLA
and AGLA).
At 360 calls, median relative orbit errors $e(t_n)/e(t_0)$
are 0.9933, 0.5410 and 0.3588, respectively; at 1,440 calls
they are 0.9733, 0.0170 and 0.00211.
Radial starts exhibit the opposite ordering: GLA removes
a sufficiently small radial perturbation in one step,
whereas optimal AGLA retains the factor $-q_0$.
These results support the predicted local minimax advantage,
not pointwise or deployable Online superiority.
Across four perturbation scales, AGLA outperforms optimal
FGLA on 95/96 dominant-mode pairs at 360 calls, with one
larger-perturbation exception (Appendix~\ref{app:protocol}).

\paragraph{Spectral mismatch.}
We sweep nine predeclared estimated-gap ratios $(1-\ell)/g$,
the two exact tolerance endpoints, and optimal FGLA,
using dominant and radial starts of size $10^{-6}$:
576 trajectories and 5,184 checkpoints per run.
The median relative discrepancy between predicted and measured
two-step errors is $7.0\times10^{-9}$ for dominant modes and
$1.07\times10^{-10}$ for radial modes.
Maximum non-floor discrepancies are 0.713\% (primary run)
and 2.498\% (CPU replication).
Discrepancies above 0.1\% occur only for predicted errors below
$10^{-10}$, consistent with finite-precision effects whose cause
has not been independently isolated.
We retain the predeclared floor $10^{-12}$ and report all
non-floor errors. Tolerance classifications follow the theorem,
not fitted asymptotic slopes (Appendix~\ref{app:protocol}).

\subsection{Matched-budget adaptive execution}\label{sec:budget}
\paragraph{Protocol.}
For each file/profile, we use three transverse scales
(0.001, 0.01, 0.05), three phase-jitter scales
(0.05, 0.15, 0.30), signal noise of scale 0.1, and random
phase, with one paired seed per setting.
This gives 144 historical perturbations, 24 signal-noise starts,
and 24 random-phase starts per method.
Joint success requires $e(t)\le0.1e(t_0)$ and
$r_{\rm mag}(t)\le10^{-5}$, evaluated at the committed state
$t$, not its extrapolation. We also report the two criteria
separately.

We compare GLA, FGLA ($\alpha=0.95$), tuned AGLA
$(0.8,1,1.1)$, Nesterov-accelerated GLA
(NAGLA H2; \citealp{cicognani2026gradient}; $\alpha_n=n/(n+3)$), its
adaptive-restart variant (RestartNAG;
\citealp{cicognani2026gradient,odonoghue2015restart}), the numerical
one-edge oracle, Online, and three variants:
NoFallback, Raw Ritz and Gram Ritz.
Tuned settings are frozen from an earlier 55-file validation
sweep; no retuning is performed on this replay.
The 202-file replay and external TIMIT pilot provide secondary
evidence (Appendix~\ref{app:protocol}).
All ten methods share a complex128 PyTorch STFT backend.
CUDA direct-SVD Online passes 16/16 parity tests against the
NumPy reference over 84 committed iterations, with maximum
normalized state discrepancy $5.45\times10^{-11}$.

Primary caps are 360 actual $G$ calls and 200 ms of synchronized
solver-group time on an NVIDIA H200 MIG 2g.35gb partition.
We report the last fully committed checkpoint within each cap.
Calls include rejected trials and diagnostics; timing includes
estimation and rollback but excludes metric evaluation and
serialization. No method stops upon success.
Six call caps and five time caps yield 21,120 budget records
from 3,840 trajectories, independently audited for pairing,
success labels, call accounting and budget selection.
Confidence intervals (CIs) use 10,000 audio-file-cluster
bootstrap resamples (12 clusters); they are exploratory and
unadjusted for multiplicity.

\begin{figure}[t]
\centering
\includegraphics[width=0.72\linewidth]{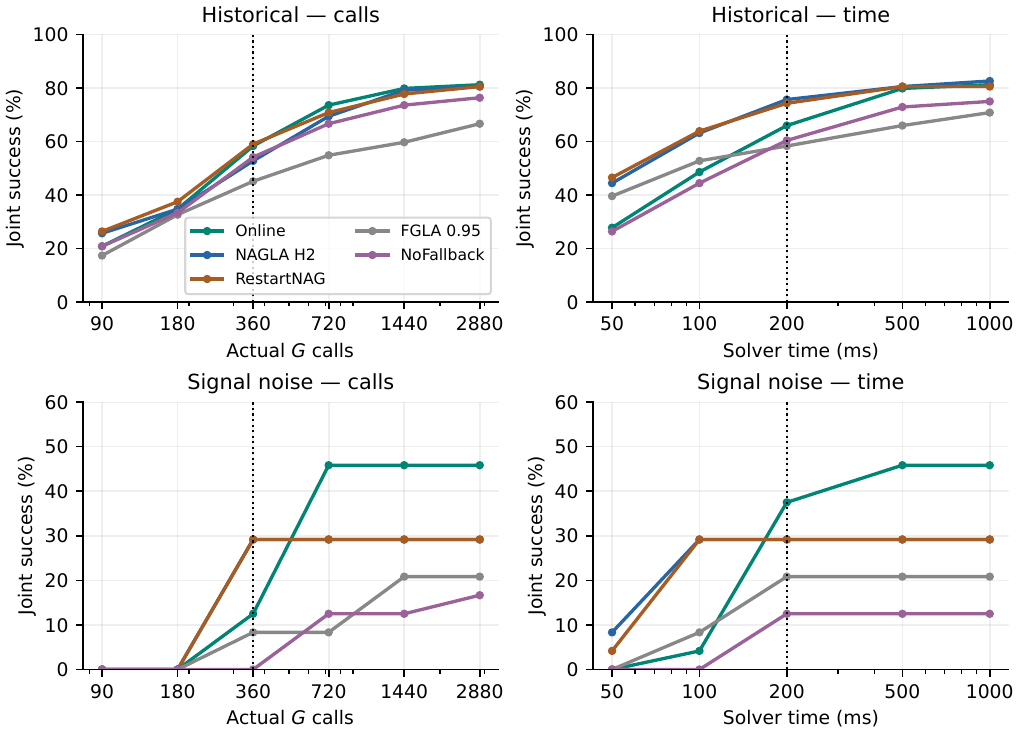}
\caption{Joint successes under matched actual calls and
synchronized solver time. Historical ($n=144$) and signal-noise
($n=24$) starts are separated; vertical lines mark the primary
caps. OnlineNoFallback isolates the rollback intervention.
Results are exploratory historical replay.}
\label{fig:budgets}
\end{figure}

\begin{table}[t]
\centering\small
\caption{Primary historical comparisons on 144 paired starts.
O/M/J: orbit, magnitude and joint successes.
Time and calls are medians at the last completed checkpoint
within the cap.}
\label{tab:primary}
\begin{tabular}{lrrrrr}\toprule
 &\multicolumn{3}{c}{360 calls}&\multicolumn{2}{c}{200 ms}\\
Method&O/M/J&ms&calls&J&calls\\\midrule
Online&123/85/84&134.60&354&95&528\\
NAGLA H2&127/78/76&63.49&356&109&1132\\
RestartNAG&125/87/85&75.72&356&107&940\\
NoFallback&122/79/78&137.86&354&87&516\\\bottomrule
\end{tabular}
\end{table}

\paragraph{Practical outcome and computational cost.}
At 360 actual calls, Online achieves 84/144 joint successes,
versus 76 for NAGLA H2 (gain 5.56 percentage points,
95\% cluster CI $[0.69,10.42]$) and 85 for RestartNAG
(difference $-0.69$, CI $[-4.86,3.47]$).
At 200 ms, Online achieves 95 versus 109 and 107
(differences $-9.72$ and $-8.33$ points,
CIs $[-16.67,-4.17]$ and $[-15.97,-2.08]$).
Table~\ref{tab:primary} shows the computational trade-off:
at 360 calls, Online requires approximately $2.12\times$
the solver time of NAGLA H2 and $1.78\times$ that of RestartNAG.
Its blockwise estimation, merit checks and diagnostic projections
add work beyond the baseline updates.
At 200 ms, the median call counts are 528, 1,132 and 940,
respectively. Thus, call-budget gains do not imply wall-clock gains.
On signal-noise starts, Online initially trails both baselines
(3 versus 7 successes at 360 calls), but reaches 11/24 at
2,880 calls and 1 s versus 7/24 for both (gain 16.67 points,
CI $[0,37.5]$; Figure~\ref{fig:budgets}).
This suggests a finite-budget robustness benefit on harder
starts, not uniform practical superiority.
Online achieves only one random-phase success at 2,880 calls;
we make no claim of global recovery.

\subsection{Why robustness and acceleration separate}
\label{sec:mechanism}
\begin{table}[t]
\centering\small
\caption{Original Online mechanism audit (call mode).
Compatibility means that the synthesized edge satisfies the
stationary tolerance at the reference orbit, not that a switched
or nonlocal block is guaranteed to accelerate.
Full traces include blocks beyond the largest call cap.}
\label{tab:mechanism}
\begin{tabular}{lrrr}\toprule
Subset & Blocks & Inside tolerance & Fraction\\\midrule
All post-warm-up&68,928&23,111&33.53\%\\
Within 360 calls&7,072&99&1.40\%\\
Near-orbit proxy&14,458&11,756&81.31\%\\\bottomrule
\end{tabular}
\end{table}

\paragraph{Spectral realization.}
The measured gaps range from $2.25\times10^{-7}$ to
$3.19\times10^{-4}$, making the tolerance in
\eqref{eq:tolerance} restrictive.
Only 1.40\% of early synthesized edges satisfy it
(Table~\ref{tab:mechanism}).
Of 68,928 full call-mode blocks, 35,042 (50.84\%) use
the ceiling $1-10^{-8}$, outside the acceleration interval
for all 24 numerical spectra.
The ceiling is reached by 108/192 trajectories:
62/144 historical, 22/24 noisy, and 24/24 random.
Within the proximity subset $e_X\le10^{-6}$, compatibility
rises to 81.31\% and the fallback fraction falls from
1.70\% overall (1,170/68,928) to 0.055\% (8/14,458).
These descriptive observations are consistent with the local
secant model, but do not establish estimator consistency or
a causal effect of clipping.
No trajectory satisfies the conservative certified-tube proxy
of Theorem~\ref{thm:safe}.

\paragraph{Adaptation and rollback.}
Despite its optimal local factor, the fixed numerical one-edge
oracle achieves only 30/144 historical successes at 360 calls,
and 1/24 noisy successes at 2,880 calls and 1 s.
Local optimality therefore need not translate into superior
finite-budget recovery.
Raw Ritz replaces the running maximum with the latest estimate
while retaining clipping; it achieves 83/144 historical successes
at 360 calls, and 116/144 historical and 10/24 noisy successes
at 2,880 calls. These comparisons do not establish a large
isolated benefit from the envelope.
NoFallback retains adaptive synthesis but commits rejected
candidates. At 360 calls, Online gains six historical successes
(84 versus 78, no losses; 4.17 points, CI $[1.39,7.64]$).
On noisy starts, rollback yields 11 versus 4 successes
at 2,880 calls (seven rescues, no losses; gain 29.17 points,
CI $[12.5,50]$), and 11 versus 3 at 1 s.
This paired intervention supports rollback's empirical role on
these starts, without establishing comparative basin enlargement.
All committed blocks satisfy the implemented tolerant descent
rule, although 11,151/68,928 call-mode blocks have negative
exact slack (Appendix~\ref{app:protocol}).
The safeguard theorem and finite-budget robustness are thus
complementary, not equivalent.
In particular, improving joint success need not imply a smaller
orbit error, as Table~\ref{tab:primary} demonstrates.

\section{Discussion and conclusion}\label{sec:discussion}

\paragraph{Geometry determines the attainable rate.}
The central finding of this work is that the local acceleration
of Griffin--Lim is governed by the structure of its realizable
spectrum, rather than by momentum tuning alone.
The radial zero mode is essential: it constrains admissible
relaxation and makes the one-edge problem the exact stationary
minimax problem for the original AGLA family.
Balancing the dominant mode against radial overshoot yields
the unique optimal design in Theorem~\ref{thm:minimax},
with a strictly smaller worst-case local root factor than
optimally tuned FGLA.
The controlled experiments confirm the predicted finite-horizon
dynamics and illustrate why minimax improvement does not imply
pointwise dominance.
More broadly, the full-interval solution remains applicable
to smooth fixed-point maps with self-adjoint PSD derivatives,
where positive lower spectral edges can arise
(Appendix~\ref{app:general}).

\paragraph{From oracle optimality to adaptive acceleration.}
Knowing the optimal design does not resolve the problem of
estimating its parameters from a trajectory.
Theorem~\ref{thm:tolerance} identifies the exact spectral
accuracy required to preserve the stationary acceleration
advantage, while Theorem~\ref{thm:ritz} explains how missing
excitation, phase leakage and conditioned secant errors can
prevent this accuracy.
In near-degenerate geometries, the relevant accuracy scale is
the spectral gap, not the eigenvalue itself.
Our mechanism audit makes this distinction concrete:
acceleration-compatible estimates are rare at early budgets,
and persistent ceiling saturation can eliminate the oracle
advantage even when the frozen design remains locally stable.
Furthermore, acceleration-compatible parameters need not
retain their advantage under switching.
These results distinguish three separate questions:
what rate is attainable, whether it can be inferred from
passive observations, and whether adaptive execution realizes it.

\paragraph{Safeguarding and practical robustness.}
The checkpoint policy addresses a complementary question:
can committed iterates converge locally when spectral
information is inaccurate?
Theorem~\ref{thm:safe} answers affirmatively without requiring
estimator consistency or eventual elimination of fallback.
Its finite-budget certificate controls progress after entry
into an invariant neighborhood, rather than the time required
to reach that neighborhood.
The paired rollback experiments provide complementary evidence:
on challenging signal-noise starts, safeguarding substantially
improves joint success at longer computational budgets.
At the same time, the matched-budget comparisons show that
the cost of spectral estimation can outweigh its benefits at
short wall-clock horizons.
Online therefore offers a geometry-informed trade-off between
local acceleration, safeguarded progress and computational cost,
rather than uniform superiority over inexpensive accelerated
baselines.

\paragraph{Limitations and outlook.}
Our guarantees concern regular nonzero-magnitude solutions,
a restricted stationary AGLA family, and exact or appropriately
controlled sufficient decrease.
They do not establish global basin enlargement, optimality
over general polynomial acceleration, or passive-estimator
consistency without excitation.
The explicit invariant neighborhood is conservative, and
none of the audited trajectories satisfies its certified-tube
proxy.
In floating-point execution, 11,151 of 68,928 call-mode blocks
have negative exact-descent slack, with maximum absolute
violation $9.97\times10^{-15}$, although none violates the
implemented tolerance.
These blocks are not confined to near-orbit states; the
exact-arithmetic theorem therefore cannot be interpreted
as a verified guarantee for every floating-point step.
Our replay population is small and reused; numerical spectral
agreement is not a rigorous eigenvalue certificate, and timing
reflects the reference implementation on one GPU partition.
These limitations motivate more selective spectral estimation,
policies that can recover from persistent overestimation,
and safeguards that better balance descent against accelerated
local dynamics.
In conclusion, the contribution of this work is a precise
connection between local geometry, optimal stationary
acceleration, spectral-estimation accuracy and safeguarded
adaptation.
By separating these mechanisms mathematically and testing
them under matched computational budgets, we establish both
the attainable local acceleration of Griffin--Lim and the
conditions and costs associated with realizing it in practice.

\bibliographystyle{plainnat}
\bibliography{references}
\clearpage
\appendix
\input{appendix/A_geometry}
\input{appendix/B_minimax}
\input{appendix/C_tolerance}
\input{appendix/D_ritz}
\input{appendix/E_safeguard}
\input{appendix/F_switching}

\input{appendix/G_general}
\input{appendix/H_experiments}
\end{document}

%% file: appendix/A_geometry.tex
\section{Projection geometry and the phase quotient}
\label{app:geometry}

\paragraph{Proof of Theorem~\ref{thm:geo}.}
Set $u_i=c_i^\star/s_i$. The real tangent line to the
$i$th magnitude circle at $c_i^\star$ is $iu_i\R$.
Differentiating $p_i(z)=s_i z/|z|$ gives
$Dp_i(c_i^\star)[w]=w-u_i\Re(\bar u_iw)=P_{iu_i\R}w$.
Hence $J=P_\U P_V|_\U$.
For $x,y\in\U$, $\ip{x}{Jy}=\ip{P_Vx}{P_Vy}$,
establishing self-adjointness and $0\preceq J\preceq I$.
Let $Q_\U,Q_V$ be orthonormal basis matrices for $\U,V$
in real coordinates. The matrix of $J$ is
$(Q_V^\top Q_\U)^\top(Q_V^\top Q_\U)$, yielding the squared
principal cosines, with additional zeros if
$\dim_\R\U>\dim_\R V$.
Equality $\ip{x}{Jx}=\norm{x}^2$ holds precisely when
$x\in\U\cap V$, so $\ker(I-J)=\R ic^\star$.
Since $c^\star\perp_\R V$, we have $Jc^\star=0$.
Multiplication by $i$ commutes with $P_\U$ and interchanges
$V$ and $V^\perp$, giving $J(ih)=i(I-J)h$.
Thus multiplication by $i$ maps the unit eigenspace
bijectively onto the zero eigenspace, proving
$\ker J=\R c^\star$.
The remaining eigenvalues form complementary pairs in $(0,1)$
on the invariant horizontal space $W$.
Since $\dim_\C\U\ge2$, this spectrum is nonempty and its
maximum is at least $1/2$.
The radial zero mode remains in $N$, establishing
\eqref{eq:edges}.

\paragraph{Local isolation.}
For $c\in\U$ sufficiently close to $\Ostar$, rotate $c$ by
$e^{-i\phi}$, where $\phi=\arg((c^\star)^*c)$.
The aligned representative is $c^\star+h$, with $h\in N$
and $\norm{h}=\dist(c,\Ostar)$.
For $F(c)=|c|-s$,
\[
 \norm{DF(c^\star)h}^2
 =\norm{P_{V^\perp}h}^2
 =\ip{h}{(I-J)h}
 \ge g\norm{h}^2.
\]
Since all $s_i>0$, $F$ is smooth near $c^\star$.
Taylor's formula therefore gives
$\norm{F(c)}\ge\sqrt{g}\norm{h}/2$ in a sufficiently small
neighborhood, using phase invariance of $F$.
Feasibility forces $h=0$, proving local isolation modulo phase.
Appendix~\ref{app:safe} provides a quantitative neighborhood.

\paragraph{Two-step quotient.}
Let $X^\star=(c^\star,c^\star)$.
The maps in \eqref{eq:update} fix $\Xstar$ pointwise and
commute locally with simultaneous phase rotations.
A local quotient chart is the real normal slice at $X^\star$,
perpendicular to $(ic^\star,ic^\star)$.
For a nearby pair $X=(t,t^-)$, align both components by
$e^{-i\phi}$, where $\phi=\arg((c^\star)^*(t+t^-))$.
The argument is well-defined near $\Xstar$, and the aligned
displacement from $X^\star$ has norm $\dist(X,\Xstar)$.
The quotient derivative is the orthogonal compression onto
this normal slice.
In a real orthonormal eigenbasis of $J$, each transverse mode
has companion matrix $M_\lambda$ from Section~\ref{sec:minimax}.
The phase block has characteristic polynomial
$(r-1)(r-C_1)$; removing the common phase leaves the
relative-phase root $C_1$, represented by the difference
of the two phase coordinates.
Writing $\sigma(A)$ for the spectrum of an operator $A$,
the quotient spectral radius is therefore
\[
 \max\left\{
 \max_{\lambda\in\sigma(J|_N)}\rho(M_\lambda),\,|C_1|
 \right\}.
\]
Smoothness gives a quadratic local remainder, uniform on
compact parameter subsets of the admissible family.
For any fixed design with quotient radius $Q<1$, an equivalent
norm makes the induced derivative norm at most $Q+\delta$
for arbitrarily small $\delta>0$.
Local contraction then yields convergence modulo phase and
$\limsup_{n\to\infty}\dist(X_n,\Xstar)^{1/n}\le Q$,
without requiring diagonalizable companion matrices.

%% file: appendix/B_minimax.tex
\section{Exact modal design and finite-horizon behavior}
\label{app:minimax}

This appendix establishes the exact stationary minimax design
of Theorem~\ref{thm:minimax} and clarifies the distinction between
asymptotic root factors and finite-horizon behavior.
We first characterize radius feasibility, then prove the lower
bound, attainment, and uniqueness of the optimal AGLA parameters.
Finally, we compare the dominant and radial modes and derive
a matrix-power bound that remains valid for repeated roots.

\paragraph{Radius feasibility.}
Consider a real monic quadratic
\[
 p(r)=r^2-Ar+C,
\]
with roots $r_1,r_2\in\C$.
For a prescribed radius $q>0$, both roots lie in the closed
disk $\{r\in\C:|r|\le q\}$ if and only if
\begin{equation}\label{eq:app-jury}
 |C|\le q^2,\qquad
 q^2-qA+C\ge0,\qquad
 q^2+qA+C\ge0.
\end{equation}
These conditions follow from the quadratic Jury test after
the substitution $r=qz$.
For completeness, they also admit a direct proof.

Necessity follows from Vieta's identity $C=r_1r_2$
and the endpoint inequalities
\[
 p(q)=(q-r_1)(q-r_2)\ge0,\qquad
 p(-q)=(-q-r_1)(-q-r_2)\ge0.
\]
For real roots in $[-q,q]$, both products are nonnegative.
For nonreal roots, the roots form a conjugate pair, and
each product is a squared modulus.

Conversely, suppose \eqref{eq:app-jury} holds.
If the roots are nonreal, their common squared modulus is
$C$, so $|r_1|=|r_2|\le q$.
If a real root satisfies $r_1>q$, the product bound
$|r_1r_2|\le q^2$ forces $|r_2|<q$.
Consequently,
\[
 p(q)=(q-r_1)(q-r_2)<0,
\]
a contradiction.
Similarly, a real root $r_1<-q$ would imply $p(-q)<0$.
Thus all roots lie in the closed disk.
The argument includes roots on the boundary and repeated roots.

For the modal polynomials $p_\lambda$ in
Section~\ref{sec:minimax}, the coefficients $A_\lambda,C_\lambda$
are affine in $\lambda$.
Splitting the product condition into
$-q^2\le C_\lambda\le q^2$ makes all four inequalities affine
in $\lambda$.
Therefore, feasibility throughout $[0,L]$ is equivalent to
feasibility at its two endpoints.

In particular,
\begin{equation}\label{eq:app-endpoint-reduction}
 \max_{\lambda\in[0,L]}\rho(M_\lambda)
 =
 \max\{\rho(M_0),\rho(M_L)\}.
\end{equation}
The same maximum holds over the actual discrete transverse
spectrum, because Theorem~\ref{thm:geo} establishes that
both $0$ and $L$ are realized eigenvalues.
Hence the interval formulation introduces no conservatism
into the original Griffin--Lim minimax problem.

\paragraph{Proof of Theorem~\ref{thm:minimax}.}
We divide the proof into the lower bound, attainment,
uniqueness, and the optimal FGLA comparison.

\smallskip
\noindent\emph{Step 1: A universal lower bound within AGLA.}
Consider an admissible stationary parameter triple
$\theta=(\alpha,\beta,\gamma)$ satisfying
$\alpha,\beta\ge0$ and $\gamma>0$.
Suppose its transverse root factor is at most $q\in(0,1)$.
The modal coefficients in \eqref{eq:coeff} satisfy
\begin{equation}\label{eq:app-coeff-difference}
 A_\lambda-C_\lambda=1-\gamma(1-\lambda).
\end{equation}
At the dominant edge $L$, the second Jury inequality in
\eqref{eq:app-jury} gives
\[
 \begin{aligned}
 0
 &\le q^2-qA_L+C_L\\
 &=q^2-q(A_L-C_L)+(1-q)C_L.
 \end{aligned}
\]
Since $C_L\le q^2$ and $q<1$, we obtain
\[
 q(A_L-C_L)
 \le q^2+(1-q)C_L
 \le 2q^2-q^3.
\]
Dividing by $q>0$ and applying
\eqref{eq:app-coeff-difference} yields
\[
 1-\gamma(1-L)\le 2q-q^2.
\]
Equivalently,
\begin{equation}\label{eq:app-gamma-lower}
 {
 \gamma\ge\frac{(1-q)^2}{1-L}.
 }
\end{equation}
This is a necessary relaxation bound imposed by the
dominant spectral mode.

We now distinguish two regimes.
If $\gamma\le1$, then \eqref{eq:app-gamma-lower} implies
\[
 (1-q)^2\le1-L,
\]
and therefore,
\[
 q\ge q_F(L):=1-\sqrt{1-L}.
\]
Thus, without over-relaxation, no admissible stationary AGLA
design can improve on this lower bound.
Suppose instead that $\gamma>1$.
At the radial edge $\lambda=0$, we have
\[
 A_0=(1-\gamma)(1+\beta),\qquad
 C_0=(1-\gamma)\beta.
\]
The third Jury inequality in \eqref{eq:app-jury} becomes
\[
 \begin{aligned}
 0
 &\le q^2+qA_0+C_0\\
 &=q^2-(\gamma-1)[q+(1+q)\beta].
 \end{aligned}
\]
Because $\beta\ge0$,
\[
 (\gamma-1)q\le q^2,
\]
which gives the complementary relaxation bound
\begin{equation}\label{eq:app-gamma-upper}
 {\gamma\le1+q.}
\end{equation}
Combining \eqref{eq:app-gamma-lower} and
\eqref{eq:app-gamma-upper}, we obtain
\[
 (1-q)^2\le(1-L)(1+q).
\]
After rearrangement,
\begin{equation}\label{eq:app-q-quadratic}
 q^2-(3-L)q+L\le0.
\end{equation}
Let $q_0(L)$ be the smaller root of this quadratic:
\[
 q_0(L)=
 \frac{3-L-\sqrt{(1-L)(9-L)}}{2}.
\]
The polynomial in \eqref{eq:app-q-quadratic} is positive
at zero. Writing $\tau=q_F(L)$, we have
$L=2\tau-\tau^2$, and its value at $\tau$ is
\[
 \tau^2-(3-L)\tau+L
 =-\tau(1-\tau)^2<0.
\]
Hence
\[
 0<q_0(L)<q_F(L)<L.
\]
The last inequality follows directly from
$L=2q_F-q_F^2$ and $0<q_F<1$.

Consequently, both relaxation regimes satisfy the common
lower bound
\begin{equation}\label{eq:app-minimax-lower}
 \max_{\lambda\in[0,L]}\rho(M_\lambda)\ge q_0(L).
\end{equation}
Designs with root factor at least one satisfy this bound
trivially. A hypothetical zero-radius design would satisfy
the feasibility conditions for every positive $q$ and would
contradict \eqref{eq:app-minimax-lower}.
Thus the bound covers the entire admissible stationary family.

\smallskip
\noindent\emph{Step 2: Attainment of the lower bound.}
Set $q=q_0(L)$.
The defining quadratic identity gives
\begin{equation}\label{eq:app-optimal-identities}
 (1-q)^2=(1-L)(1+q),
 \qquad
 L=\frac{q(3-q)}{1+q}.
\end{equation}
Choose the parameters
\[
 \beta^\star=0,\qquad
 \gamma^\star=1+q,\qquad
 \alpha^\star=\frac{q}{3-q}.
\]
These parameters are admissible, and their modal product
coefficient is
\[
 C_\lambda
 =\gamma^\star\lambda\alpha^\star
 =\frac{q(1+q)}{3-q}\lambda
 =q^2\frac{\lambda}{L}.
\]

At the radial edge $\lambda=0$,
\[
 A_0=-q,\qquad C_0=0,
\]
so
\[
 p_0(r)=r(r+q).
\]
At the dominant edge $\lambda=L$, we have $C_L=q^2$.
Using \eqref{eq:app-coeff-difference} and
\eqref{eq:app-optimal-identities},
\[
 \begin{aligned}
 A_L-C_L
 &=1-(1+q)(1-L)\\
 &=1-(1-q)^2\\
 &=2q-q^2.
 \end{aligned}
\]
Thus, $A_L=2q$ and
\[
 p_L(r)=r^2-2qr+q^2=(r-q)^2.
\]

Both endpoint polynomials have spectral radius exactly $q$.
The endpoint reduction \eqref{eq:app-endpoint-reduction}
therefore yields
\[
 \max_{\lambda\in[0,L]}\rho(M_\lambda)=q=q_0(L).
\]
Together with \eqref{eq:app-minimax-lower}, this proves
attainment of the exact transverse minimax value.

\smallskip
\noindent\emph{Step 3: Uniqueness of the optimal parameters.}
Suppose an admissible stationary triple attains the root
factor $q=q_0(L)$.
Since $q_0(L)<q_F(L)$, Step~1 excludes $\gamma\le1$.
Hence both relaxation bounds apply.
By \eqref{eq:app-optimal-identities}, they coincide:
\[
 \frac{(1-q)^2}{1-L}=1+q.
\]
Therefore,
\[
 \gamma=1+q.
\]
Substituting this value into the radial Jury inequality gives
\[
 \begin{aligned}
 0
 &\le q^2-q[q+(1+q)\beta]\\
 &=-q(1+q)\beta.
 \end{aligned}
\]
Since $q>0$ and $\beta\ge0$, necessarily $\beta=0$.
The dominant-edge identity now gives
$A_L-C_L=2q-q^2$.
Substituting this into the upper-edge Jury inequality,
\[
 \begin{aligned}
 0
 &\le q^2-q(A_L-C_L)+(1-q)C_L\\
 &=(1-q)(C_L-q^2).
 \end{aligned}
\]
Since $q<1$ and $C_L\le q^2$, we must have $C_L=q^2$.
With $\beta=0$ and $\gamma=1+q$, this requires
\[
 (1+q)L\alpha=q^2.
\]
Using \eqref{eq:app-optimal-identities} once more,
\[
 \alpha=\frac{q^2}{(1+q)L}
 =\frac{q}{3-q}.
\]

Thus all three parameters are uniquely determined:
\[
 (\alpha,\beta,\gamma)
 =
 \left(\frac{q_0}{3-q_0},\,0,\,1+q_0\right),
 \qquad q_0=q_0(L).
\]
The second inertia channel cannot improve the stationary
minimax value: every optimal triple necessarily has $\beta=0$.

\smallskip
\noindent\emph{Step 4: Optimality on the full phase quotient.}
The transverse problem alone does not account for the
secondary phase mode.
As established in Appendix~\ref{app:geometry}, quotienting
the common phase removes the unit root but retains the
relative-phase root $C_1$.

At the optimal AGLA parameters,
\[
 C_1
 =\gamma^\star\alpha^\star
 =\frac{q_0^2}{L}
 <q_0,
\]
where the strict inequality follows from $q_0<L$.
Therefore, the full quotient radius of the optimal design is
\[
 \max\left\{
 \max_{\lambda\in\sigma(J|_N)}\rho(M_\lambda),
 |C_1|
 \right\}
 =q_0.
\]
Every admissible design has a full quotient radius at least
as large as its transverse radius, which is bounded below
by $q_0$.
The transverse optimizer therefore attains the full quotient
minimum. Its uniqueness also follows: any full quotient
optimizer must attain the transverse minimum and hence
coincide with the triple established in Step~3.

\smallskip
\noindent\emph{Step 5: Optimal FGLA and the strict hierarchy.}
In the FGLA subfamily, $\gamma=1$ and $\beta$ has no effect
on the recurrence.
The bound \eqref{eq:app-gamma-lower} reduces to
\[
 q\ge q_F(L)=1-\sqrt{1-L}.
\]
Let $q=q_F(L)$ and choose
\[
 \alpha_F=\frac{q^2}{L}
 =\frac{q}{2-q},
\]
using $L=2q-q^2$.
The modal coefficients become
\[
 A_\lambda=\lambda(1+\alpha_F),
 \qquad C_\lambda=\lambda\alpha_F.
\]
At the radial edge, $p_0(r)=r^2$.
At the dominant edge,
\[
 A_L=L+q^2=2q,\qquad C_L=q^2,
\]
so $p_L(r)=(r-q)^2$.
The endpoint reduction proves that FGLA attains the radius
$q_F(L)$.
Its secondary phase root satisfies
\[
 C_1=\alpha_F=\frac{q_F^2}{L}<q_F,
\]
so the same optimal value holds on the full quotient.

Moreover, attaining $q_F$ forces equality in the dominant-edge
bound, hence $C_L=q_F^2$ and $\alpha=\alpha_F$.
The effective FGLA inertia is therefore unique, although
$\beta$ remains irrelevant when $\gamma=1$.

Combining these results gives
\[
 {
 q_0(L)<q_F(L)<L.
 }
\]
This completes the proof of Theorem~\ref{thm:minimax}.
\hfill$\square$

\paragraph{Interpretation of the optimal design.}
The proof identifies the precise mechanism responsible for
the stationary improvement.
The dominant mode requires sufficiently large relaxation,
as expressed by \eqref{eq:app-gamma-lower}, whereas the
radial zero mode limits the admissible overshoot through
\eqref{eq:app-gamma-upper}.
The optimal design balances these two constraints exactly.
At this balance, the dominant mode is critically damped
with a repeated positive root $q_0$, while the radial mode
has the negative root $-q_0$.

This balance also clarifies why the extra inertia parameter
$\beta$ cannot improve the optimum.
A positive $\beta$ tightens the radial Jury constraint,
reducing the admissible relaxation without removing the
dominant-edge lower bound.
The exact optimizer therefore uses one inertial channel
together with over-relaxation.

The gain persists in the nearly degenerate regime.
Writing $g=1-L$, the exact factors satisfy
\[
 \begin{aligned}
 q_F(L)&=1-\sqrt{g},\\
 q_0(L)&=1-\sqrt{2g}+\frac{g}{2}
          +O(g^{3/2}),
 \qquad g\downarrow0.
 \end{aligned}
\]
Consequently,
\[
 \lim_{g\downarrow0}
 \frac{1-q_0(1-g)}{1-q_F(1-g)}
 =\sqrt{2}.
\]
Thus optimal AGLA improves the leading-order stationary
root-factor gap over optimal FGLA.
This is a statement about local spectral rates, not a
wall-clock speedup or a uniform finite-horizon advantage
over arbitrary perturbations.

\paragraph{Finite-horizon comparison on the dominant mode.}
Let $v\in N$ be a unit eigenvector of $J$ with eigenvalue
$L$, and consider the corresponding scalar linearized
perturbation $z_n$.
For either optimal stationary design, the dominant-mode
characteristic polynomial is $(r-q)^2$, with
$q=q_0(L)$ for AGLA and $q=q_F(L)$ for FGLA.
The recurrence is therefore
\begin{equation}\label{eq:app-double-root}
 z_{n+1}=2qz_n-q^2z_{n-1}.
\end{equation}

For zero initial momentum, $z_{-1}=z_0$.
In particular,
\[
 z_1=(2q-q^2)z_0.
\]
The general solution of \eqref{eq:app-double-root} is
$(a_0+b_0n)q^n$, where $a_0,b_0$ are determined by the
initial conditions.
Substituting $z_0$ and $z_1$ gives the exact formula
\begin{equation}\label{eq:app-dominant-trajectory}
 z_n=H_n(q)z_0,\qquad
 H_n(q):=[1+n(1-q)]q^n.
\end{equation}
For every integer $n\ge1$,
\[
 \frac{\partial H_n(q)}{\partial q}
 =n(n+1)(1-q)q^{n-1}>0,
 \qquad 0<q<1.
\]
Since $q_0(L)<q_F(L)$, it follows that
\begin{equation}\label{eq:app-finite-dominance}
 H_n(q_0(L))<H_n(q_F(L)),
 \qquad n\ge1.
\end{equation}

Thus optimal AGLA yields strictly smaller linearized
dominant-mode error than optimal FGLA at every positive
finite horizon under zero initial momentum.
The comparison is stronger than an asymptotic
spectral-radius ordering, because it explicitly accounts
for the repeated-root transient.

The result also gives the corresponding two-step state
prediction. For $n\ge1$,
\[
 \frac{\norm{(z_n,z_{n-1})}}
      {\norm{(z_0,z_{-1})}}
 =
 \sqrt{\frac{H_n(q)^2+H_{n-1}(q)^2}{2}},
\]
provided $z_0\ne0$.
This quantity is the normalized error of the linearized
two-step state along the dominant eigenmode.
It is useful when comparing the state-space predictions
with nonlinear trajectory measurements.

To connect the modal formula with the nonlinear iteration,
consider the initial pair
\[
 t_{-1}=t_0=c^\star+\varepsilon v,
\]
where $\varepsilon\in\R$ is sufficiently small.
For either fixed oracle design, smoothness near the regular
solution and differentiability of finite compositions imply,
for every fixed $n$,
\[
 t_n=c^\star+\varepsilon H_n(q)v+O(\varepsilon^2).
\]
Since $v$ is transverse to the phase orbit,
\[
 \dist(t_n,\Ostar)
 =|\varepsilon|H_n(q)+O(\varepsilon^2).
\]
The strict leading-order ordering
\eqref{eq:app-finite-dominance} therefore persists for
sufficiently small nonzero $\varepsilon$ at each fixed
positive horizon.

The size of the admissible perturbation may depend on
the horizon and the local geometry.
Accordingly, this result does not assert uniform-in-horizon
dominance, nor does it extend to arbitrary mixtures of
spectral modes or arbitrary initial momentum.

\paragraph{Exact nonlinear radial comparison.}
The radial mode exhibits a fundamentally different behavior.
Consider a purely radial, zero-momentum initialization
\[
 t_{-1}=t_0=(1+\varepsilon)c^\star,
\]
with $\varepsilon\in\R$ sufficiently small.
For every positive scalar $\zeta>0$,
\begin{equation}\label{eq:app-radial-projection}
 G(\zeta c^\star)=c^\star,
\end{equation}
because the magnitude projection removes the positive
scaling and $c^\star$ already belongs to $\U$.

For standard GLA, \eqref{eq:app-radial-projection} immediately
gives $t_1=c^\star$.
For optimal FGLA, the first query is also $t_0$ because the
initial momentum vanishes, so again $t_1=c^\star$.
The next extrapolated query is
\[
 c_1=t_1+\alpha_F(t_1-t_0)
     =(1-\alpha_F\varepsilon)c^\star.
\]
For sufficiently small $\varepsilon$, the scalar
$1-\alpha_F\varepsilon$ is positive.
Hence $t_2=c^\star$, and all subsequent iterates remain at
the solution.

In contrast, consider optimal AGLA.
Since $\beta^\star=0$ and $\gamma^\star=1+q_0$, whenever
the extrapolated query is a positive multiple of $c^\star$,
the update satisfies
\[
 \begin{aligned}
 t_{n+1}
 &=(1-\gamma^\star)t_n
   +\gamma^\star c^\star\\
 &=-q_0t_n+(1+q_0)c^\star.
 \end{aligned}
\]
Subtracting $c^\star$ gives
\[
 t_{n+1}-c^\star=-q_0(t_n-c^\star).
\]
Consequently, the exact radial trajectory is
\begin{equation}\label{eq:app-radial-trajectory}
 {
 t_n-c^\star=(-q_0)^n\varepsilon c^\star,
 \qquad n\ge0.
 }
\end{equation}

It remains to verify that the extrapolated queries stay
positive, so that this recurrence is valid at every step.
Write
\[
 t_n=(1+\delta_n)c^\star,\qquad
 \delta_n=(-q_0)^n\varepsilon.
\]
For $n\ge1$, the extrapolated query is
\[
 c_n=
 \bigl[1+\delta_n+
       \alpha^\star(\delta_n-\delta_{n-1})\bigr]c^\star.
\]
Since $0<q_0<1$,
\[
 |\delta_n|\le|\varepsilon|,
 \qquad
 |\delta_n-\delta_{n-1}|\le2|\varepsilon|.
\]
Thus the deviation of the query's radial coefficient
from one is at most
\[
 (1+2\alpha^\star)|\varepsilon|.
\]
Choosing
\[
 |\varepsilon|<\frac{1}{1+2\alpha^\star}
\]
ensures positivity of every query, including the initial
one. Induction then establishes
\eqref{eq:app-radial-trajectory} for all $n\ge0$.

For nonzero $\varepsilon$ in this range,
\[
 \dist(t_n,\Ostar)
 =q_0^n|\varepsilon|\,\norm{c^\star}>0
\]
at every finite horizon, whereas GLA and FGLA attain zero
iterate error after one step.

This is an exact nonlinear counterexample to pointwise
superiority of optimal AGLA.
It does not contradict Theorem~\ref{thm:minimax}:
the theorem minimizes the worst-case root factor over
the entire realizable transverse spectrum, rather than
minimizing the error of every individual mode.

\paragraph{Matrix powers and repeated-root transients.}
We conclude with a bound that does not require distinct
roots or diagonalizable companion matrices.

Let
\[
 M=
 \begin{pmatrix}
 A&-C\\
 1&0
 \end{pmatrix}
\]
be a real companion matrix whose characteristic roots
$r_1,r_2$ satisfy $|r_1|,|r_2|\le q$ for some $q>0$.
Define, for integers $j\ge0$,
\[
 b_j=\sum_{i=0}^{j}r_1^{\,j-i}r_2^{\,i}.
\]
In particular, $b_0=1$ and $b_1=r_1+r_2=A$.
By Vieta's identities, $r_1r_2=C$, and the sequence
satisfies
\[
 b_j=Ab_{j-1}-Cb_{j-2},\qquad j\ge2.
\]

The Cayley--Hamilton theorem gives
\[
 M^2=AM-CI.
\]
Using the recurrence for $b_j$, induction yields
\begin{equation}\label{eq:app-matrix-power}
 M^n=b_{n-1}M-Cb_{n-2}I,\qquad n\ge2.
\end{equation}
The definition of $b_j$ is valid even when $r_1=r_2$;
no division by the root difference is required.

Since each summand in $b_j$ has modulus at most $q^j$,
\[
 |b_j|\le(j+1)q^j,\qquad |C|\le q^2.
\]
Taking the induced Euclidean operator norm, denoted
$\norm{\cdot}_2$, in \eqref{eq:app-matrix-power} gives
\[
 \begin{aligned}
 \norm{M^n}_2
 &\le |b_{n-1}|\norm{M}_2
      +|C|\,|b_{n-2}|\\
 &\le nq^{n-1}\norm{M}_2
      +(n-1)q^n.
 \end{aligned}
\]
Therefore,
\begin{equation}\label{eq:app-matrix-power-bound}
 {
 \norm{M^n}_2
 \le nq^{n-1}\norm{M}_2+(n-1)q^n,
 \qquad n\ge2.
 }
\end{equation}

When the roots coincide at $r_1=r_2=r$, the coefficient
reduces to $b_j=(j+1)r^j$, explaining the possible
polynomial prefactor in the transient.
Nevertheless, if $\rho(M)\le q<1$, the bound still implies
\[
 \limsup_{n\to\infty}\norm{M^n}_2^{1/n}\le q.
\]
Repeated roots therefore affect finite-horizon behavior
without changing the asymptotic root factor.

This distinction is particularly relevant at the exact
minimax design, where the dominant mode has a repeated
root. Accordingly, our controlled experiments compare
measured trajectories against the analytical finite-horizon
predictions rather than interpreting arbitrary finite-window
exponential fits as estimates of the asymptotic root factor.

%% file: appendix/C_tolerance.tex
\section{Proof of the sharp spectral-mismatch theorem}
\label{app:tolerance}

Theorem~\ref{thm:tolerance} characterizes the effect of spectral
estimation error on the stationary one-edge AGLA design.
The proof separates two questions: whether a synthesized design
is locally stable, and whether its local root factor is strictly
smaller than that of optimally tuned FGLA.
We establish the exact mismatch radius, derive the necessary
and sufficient acceleration interval, and characterize its
limiting behavior as the true spectral gap approaches zero.

\paragraph{Notation and synthesized design.}
Let $L\in(0,1)$ denote the true dominant transverse eigenvalue,
and let $\ell\in[0,1)$ be the estimated edge used for parameter
synthesis. Define
\[
 u=q_0(\ell),\qquad
 d_u=\frac{u(1+u)}{3-u},\qquad
 h(u)=\frac{u(3-u)}{1+u},
\]
where $q_0$ is the optimal AGLA root factor in \eqref{eq:q0},
extended by $q_0(0)=0$.
The optimality identity in Appendix~\ref{app:minimax} gives
$\ell=h(u)$.

The synthesized parameters are
\[
 \alpha(u)=\frac{u}{3-u},\qquad
 \beta(u)=0,\qquad
 \gamma(u)=1+u.
\]
Substituting these parameters into \eqref{eq:coeff} yields
\begin{equation}\label{eq:app-mismatch-coeff}
 \begin{aligned}
 A_\lambda(u)&=-u+(1+u+d_u)\lambda,\\
 C_\lambda(u)&=d_u\lambda.
 \end{aligned}
\end{equation}
In this appendix, write
\[
 p_\lambda(r;u)=r^2-A_\lambda(u)r+C_\lambda(u)
\]
for the corresponding characteristic polynomial and
\[
 M_\lambda(u)=
 \begin{pmatrix}
 A_\lambda(u)&-C_\lambda(u)\\
 1&0
 \end{pmatrix}
\]
for its companion matrix.

Since $0\le u<1$, we have
\[
 0\le d_u\le u<1,
\]
with $d_u<u$ whenever $u>0$.
In particular, the synthesized design is well-defined throughout
$\ell\in[0,1)$.

\paragraph{Step 1: Stability for every frozen estimate.}
We first show that every synthesized design is locally stable
modulo phase, even when the estimated edge is inaccurate.

For every $\lambda\in[0,L]$,
\[
 |C_\lambda(u)|=d_u\lambda<1.
\]
The remaining strict unit-disk Jury inequalities are
\[
 \begin{aligned}
 1-A_\lambda(u)+C_\lambda(u)
 &=(1+u)(1-\lambda)>0,\\
 1+A_\lambda(u)+C_\lambda(u)
 &=1-u+(1+u+2d_u)\lambda>0.
 \end{aligned}
\]
Both are strict because $u<1$ and $\lambda\le L<1$.

The quadratic Jury criterion established in
Appendix~\ref{app:minimax} therefore implies
\[
 \rho(M_\lambda(u))<1,
 \qquad \lambda\in[0,L].
\]
The secondary phase root is
\[
 C_1(u)=d_u<1.
\]
Thus, the full quotient derivative is Schur stable.
At the radial edge $\lambda=0$, the polynomial is
\[
 p_0(r;u)=r(r+u),
\]
so the radial root factor is exactly $u$.
By endpoint reduction and the inequality $d_u\le u$,
the full quotient radius is
\begin{equation}\label{eq:app-exact-mismatch-radius}
 {
 R(L,u)=\max\{u,\rho(M_L(u))\}<1.
 }
\end{equation}

The smooth quotient argument in Appendix~\ref{app:geometry}
then establishes local convergence modulo phase for each fixed
$\ell\in[0,1)$, with asymptotic root-rate upper bound $R(L,u)$.

This stability statement does not require the estimate to lie
near the true edge. Accuracy becomes essential only when one
asks for a strict acceleration advantage.

\paragraph{Step 2: Exact radius under spectral mismatch.}
We next characterize which mode determines
\eqref{eq:app-exact-mismatch-radius}.

\smallskip
\noindent\emph{Case 1: Overestimation or exact estimation
($\ell\ge L$).}
When $\ell>0$, the synthesized design is the exact minimax
design for the interval $[0,\ell]$.
By Theorem~\ref{thm:minimax},
\[
 \max_{\lambda\in[0,\ell]}\rho(M_\lambda(u))=u.
\]
Since the true interval $[0,L]$ is contained in $[0,\ell]$,
\[
 \rho(M_\lambda(u))\le u,
 \qquad \lambda\in[0,L].
\]
The radial mode realizes equality, and therefore
\begin{equation}\label{eq:app-overestimate-radius}
 {R(L,u)=u,\qquad \ell\ge L.}
\end{equation}

Hence, overestimation makes the radial mode limiting.
In particular, an estimate close to one produces a root
factor close to one, even if the true geometry admits
substantially faster acceleration.

\smallskip
\noindent\emph{Case 2: Zero estimate ($\ell=0$).}
Here $u=q_0(0)=0$ and $d_u=0$.
The synthesized parameters reduce to
\[
 (\alpha,\beta,\gamma)=(0,0,1),
\]
which is standard GLA.
The modal polynomial is
\[
 p_\lambda(r;0)=r(r-\lambda).
\]
Consequently,
\begin{equation}\label{eq:app-zero-estimate}
 R(L,0)=L.
\end{equation}

\smallskip
\noindent\emph{Case 3: Strict underestimation
($0<\ell<L$).}
At the design edge $\ell$, the synthesized parameters are
optimal for $[0,\ell]$, so
\[
 p_\ell(r;u)=(r-u)^2.
\]
In particular, $p_\ell(u;u)=0$.
For fixed $u$, the polynomial is affine in $\lambda$.
Evaluating its derivative with respect to $\lambda$ at $r=u$
gives
\[
 \begin{aligned}
 \frac{\partial}{\partial\lambda}p_\lambda(u;u)
 &=-u(1+u+d_u)+d_u\\
 &=d_u(1-u)-u(1+u)\\
 &=-\frac{2u(1+u)}{3-u}<0.
 \end{aligned}
\]
Since $L>\ell$, it follows that
\[
 p_L(u;u)
 =p_\ell(u;u)
 +(L-\ell)\frac{\partial}{\partial\lambda}p_\lambda(u;u)
 <0.
\]

A real monic quadratic that is negative at $u$ has two
distinct real roots, one on either side of $u$.
Denote them by $r_-<r_+$, so
\[
 r_-<u<r_+.
\]
Because their product is
\[
 r_-r_+=C_L(u)=d_uL>0
\]
and $r_+>u>0$, both roots are positive.
Thus,
\[
 0<r_-<u<r_+.
\]

To locate the larger root, evaluate the polynomial at $L$:
\[
 \begin{aligned}
 p_L(L;u)
 &=L^2-A_L(u)L+C_L(u)\\
 &=L(1-L)(u+d_u)>0.
 \end{aligned}
\]
Moreover, Theorem~\ref{thm:minimax} gives
$u=q_0(\ell)<\ell<L$.
Since $p_L(u;u)<0$, $p_L(L;u)>0$, and $L>u$,
the larger root lies strictly between $u$ and $L$:
\[
 u<r_+<L.
\]
The upper spectral edge therefore determines the exact
quotient radius,
\begin{equation}\label{eq:app-underestimate-radius}
 {
 R(L,u)=r_+
 =\frac{A_L(u)+\sqrt{A_L(u)^2-4C_L(u)}}{2},
 \qquad 0<\ell<L.
 }
\end{equation}
In particular,
\[
 u<R(L,u)<L.
\]

Combining the three cases gives the exact mismatch behavior:
\begin{equation}\label{eq:app-mismatch-cases}
 R(L,u)=
 \begin{cases}
 L, & \ell=0,\\[2mm]
 \displaystyle
 \frac{A_L(u)+\sqrt{A_L(u)^2-4C_L(u)}}{2},
 & 0<\ell<L,\\[4mm]
 u, & L\le\ell<1.
 \end{cases}
\end{equation}

Thus every positive synthesized edge yields a locally stable
design. Underestimation leaves the dominant mode limiting,
whereas overestimation makes the radial mode limiting.
At exact estimation, the two limiting factors balance at
$q_0(L)$.

\paragraph{Step 3: Necessary and sufficient acceleration
tolerance.}
We now determine exactly when the synthesized design improves
on optimally tuned FGLA.

Let
\[
 \tau=q_F(L)=1-\sqrt{1-L},
\]
so that
\[
 0<\tau<1,\qquad L=\tau(2-\tau).
\]
The target inequality is
\[
 R(L,u)<\tau.
\]
Because the radial factor equals $u$, a necessary condition is
\begin{equation}\label{eq:app-radial-tolerance}
 u<\tau.
\end{equation}
This condition also controls the secondary phase root, since
$d_u\le u$.

Under \eqref{eq:app-radial-tolerance}, it remains to determine
whether
\[
 \rho(M_L(u))<\tau.
\]
By the strict radius-$\tau$ Jury criterion, this holds if and
only if
\begin{equation}\label{eq:app-tolerance-jury}
 \begin{aligned}
 |C_L(u)|&<\tau^2,\\
 \tau^2+\tau A_L(u)+C_L(u)&>0,\\
 \tau^2-\tau A_L(u)+C_L(u)&>0.
 \end{aligned}
\end{equation}

We examine these three inequalities separately.

\smallskip
\noindent\emph{Product constraint.}
The function
\[
 d_u=\frac{u(1+u)}{3-u}
\]
is strictly increasing on $[0,1)$, because
\[
 d_u'=\frac{3+6u-u^2}{(3-u)^2}>0.
\]
Hence, for $u<\tau$,
\[
 C_L(u)=d_uL<d_\tau L.
\]
Using $L=\tau(2-\tau)$,
\[
 d_\tau L
 =
 \tau^2\frac{(1+\tau)(2-\tau)}{3-\tau}.
\]
Since
\[
 (3-\tau)-(1+\tau)(2-\tau)
 =(1-\tau)^2>0,
\]
we obtain
\begin{equation}\label{eq:app-tolerance-product}
 C_L(u)<d_\tau L<\tau^2.
\end{equation}
Thus, the product constraint is automatically satisfied whenever
$u<\tau$.

\smallskip
\noindent\emph{Positive-sign constraint.}
Substituting \eqref{eq:app-mismatch-coeff} gives
\[
 \begin{aligned}
 \tau^2+\tau A_L(u)+C_L(u)
 &=
 \tau(\tau-u)\\
 &\quad+
 L\bigl[\tau(1+u+d_u)+d_u\bigr].
 \end{aligned}
\]
Both terms are nonnegative, and the first is strictly positive
under $u<\tau$.
Therefore
\begin{equation}\label{eq:app-tolerance-plus}
 \tau^2+\tau A_L(u)+C_L(u)>0.
\end{equation}

\smallskip
\noindent\emph{Negative-sign constraint.}
The only remaining restriction is
\[
 p_L(\tau;u)=\tau^2-\tau A_L(u)+C_L(u)>0.
\]
Using \eqref{eq:app-mismatch-coeff},
\[
 \begin{aligned}
 p_L(\tau;u)
 &=
 \tau^2+\tau u
 -\tau(1+u+d_u)L+d_uL\\
 &=
 \tau(1-\tau)
 \bigl[-\tau+u(1-\tau)+d_u(2-\tau)\bigr],
 \end{aligned}
\]
where the second equality uses $L=\tau(2-\tau)$.

Since $\tau(1-\tau)>0$, the sign of $p_L(\tau;u)$ is
determined by the bracket.
Multiplying that bracket by $3-u>0$ gives
\[
 \begin{aligned}
 &(3-u)
 \bigl[-\tau+u(1-\tau)+d_u(2-\tau)\bigr]\\
 &\qquad=u^2+(5-3\tau)u-3\tau.
 \end{aligned}
\]
Define
\begin{equation}\label{eq:app-tolerance-polynomial}
 B_\tau(u)=u^2+(5-3\tau)u-3\tau.
\end{equation}
Its derivative satisfies
\[
 B_\tau'(u)=2u+5-3\tau>0,
 \qquad u\ge0,
\]
so $B_\tau$ is strictly increasing on the nonnegative axis.
Furthermore,
\[
 B_\tau(0)=-3\tau<0,
\]
whereas
\[
 B_\tau(\tau)=2\tau(1-\tau)>0.
\]
Consequently, $B_\tau$ has a unique positive root in
$(0,\tau)$, given by
\begin{equation}\label{eq:app-lower-u}
 u_-(L)=
 \frac{\sqrt{(5-3\tau)^2+12\tau}-(5-3\tau)}{2}.
\end{equation}
The negative-sign Jury constraint holds precisely when
$u>u_-(L)$.

Combining the three constraints with the radial condition
\eqref{eq:app-radial-tolerance}, we conclude that
\begin{equation}\label{eq:app-exact-u-tolerance}
 {
 R(L,u)<q_F(L)
 \quad\Longleftrightarrow\quad
 u_-(L)<u<q_F(L).
 }
\end{equation}

This is a necessary and sufficient characterization,
rather than a conservative sufficient condition.

\paragraph{Step 4: The exact interval in the estimated edge.}
To express the tolerance directly in terms of $\ell$, recall
\[
 h(u)=\frac{u(3-u)}{1+u}.
\]
Its derivative is
\[
 h'(u)=\frac{(1-u)(3+u)}{(1+u)^2}>0,
 \qquad 0\le u<1.
\]
Moreover, $h(0)=0$ and
$\lim_{u\uparrow1}h(u)=1$.
Thus $h$ is a strictly increasing bijection from $[0,1)$
onto $[0,1)$, with inverse $q_0$.

Define the exact lower and upper admissible estimates by
\begin{equation}\label{eq:app-estimated-edge-bounds}
 \ell_{\min}(L)=h(u_-(L)),
 \qquad
 \ell_{\max}(L)=h(q_F(L)).
\end{equation}
Applying the monotone map $h$ to
\eqref{eq:app-exact-u-tolerance} yields
\[
 {
 R(L,q_0(\ell))<q_F(L)
 \quad\Longleftrightarrow\quad
 \ell_{\min}(L)<\ell<\ell_{\max}(L).
 }
\]
This proves the exact acceleration interval
\eqref{eq:tolerance}.

The true edge lies strictly inside the interval.
Indeed, at $\ell=L$, Theorem~\ref{thm:minimax} gives
\[
 R(L,q_0(L))=q_0(L)<q_F(L).
\]
Therefore,
\begin{equation}\label{eq:app-true-edge-interior}
 \ell_{\min}(L)<L<\ell_{\max}(L).
\end{equation}

\paragraph{Step 5: Sharpness and equality boundaries.}
We next establish that both interval boundaries are exact.

At the lower boundary, $u=u_-(L)<\tau$.
The product and positive-sign Jury constraints remain strict,
whereas
\[
 p_L(\tau;u_-(L))=0.
\]
Thus $\tau$ is a characteristic root of $M_L(u_-(L))$.
The other root equals $C_L(u_-(L))/\tau$, which lies in
$[0,\tau)$ by \eqref{eq:app-tolerance-product}.
The radial and secondary phase factors are also strictly below
$\tau$. Consequently,
\[
 R(L,u_-(L))=\tau=q_F(L).
\]

At the upper boundary, $u=\tau$.
By \eqref{eq:app-true-edge-interior}, the corresponding
estimate $\ell=h(\tau)$ exceeds $L$.
The overestimation formula \eqref{eq:app-overestimate-radius}
therefore gives
\[
 R(L,\tau)=\tau=q_F(L).
\]

Hence, both endpoints attain the FGLA benchmark exactly:
\begin{equation}\label{eq:app-tolerance-boundary-rates}
 {
 \begin{aligned}
 R(L,q_0(\ell_{\min}(L)))&=q_F(L),\\
 R(L,q_0(\ell_{\max}(L)))&=q_F(L).
 \end{aligned}
 }
\end{equation}

Outside the closed interval
$[\ell_{\min}(L),\ell_{\max}(L)]$, the exact quotient
radius is strictly larger than $q_F(L)$.
For $\ell>\ell_{\max}(L)$, this follows immediately from
the radial factor $u>\tau$.
For $\ell<\ell_{\min}(L)$, we have $u<u_-(L)$ and hence
$p_L(\tau;u)<0$, forcing a real root strictly larger
than $\tau$.

The tolerance interval is therefore sharp on both sides.
An estimate can remain locally stable while losing the strict
stationary acceleration advantage.

This completes the proof of the exact stability and acceleration
claims in Theorem~\ref{thm:tolerance}.
\hfill$\square$

\paragraph{Sharp gap asymptotics.}
The exact interval above also reveals the relevant accuracy
scale in nearly degenerate geometries.

Let
\[
 g=1-L,\qquad \widehat g=1-\ell,
\]
denote the true spectral gap and the synthesized gap,
respectively.
The identity
\begin{equation}\label{eq:app-gap-identity}
 1-h(u)=\frac{(1-u)^2}{1+u}
\end{equation}
converts the estimated-edge interval into the equivalent
gap-ratio condition
\begin{equation}\label{eq:app-exact-gap-ratio}
 {
 \frac{1-\ell_{\max}(L)}{g}
 <
 \frac{\widehat g}{g}
 <
 \frac{1-\ell_{\min}(L)}{g}.
 }
\end{equation}
We now compute the limiting endpoints as $g\downarrow0$.

\smallskip
\noindent\emph{Lower gap-ratio endpoint.}
Since $\tau=q_F(L)=1-\sqrt{g}$, we obtain
\[
 \begin{aligned}
 1-\ell_{\max}(L)
 &=1-h(\tau)\\
 &=\frac{(1-\tau)^2}{1+\tau}\\
 &=\frac{g}{2-\sqrt g}.
 \end{aligned}
\]
Expanding the denominator yields
\begin{equation}\label{eq:app-lower-gap-asymptotic}
 1-\ell_{\max}(L)
 =\frac{g}{2}+O(g^{3/2}).
\end{equation}
In particular,
\[
 \lim_{g\downarrow0}
 \frac{1-\ell_{\max}(1-g)}{g}
 =\frac12.
\]

\smallskip
\noindent\emph{Upper gap-ratio endpoint.}
Set
\[
 \delta=\sqrt g,\qquad
 v=1-u_-(L),
\]
so that $\tau=1-\delta$.
The defining equation $B_\tau(u_-(L))=0$ becomes
\[
 (1-v)^2+
 \bigl[5-3(1-\delta)\bigr](1-v)
 -3(1-\delta)=0.
\]
Collecting terms gives
\begin{equation}\label{eq:app-v-quadratic}
 v^2-(4+3\delta)v+6\delta=0.
\end{equation}
The relevant root satisfies $v\to0$ as $\delta\to0$,
because $u_-(L)\to1$ as $L\uparrow1$.

For completeness, define
\[
 F(v,\delta)=v^2-(4+3\delta)v+6\delta.
\]
At $(v,\delta)=(0,0)$,
\[
 F(0,0)=0,\qquad
 \frac{\partial F}{\partial v}(0,0)=-4\ne0.
\]
The implicit function theorem therefore gives a smooth
local root $v(\delta)$.
Differentiating $F(v(\delta),\delta)=0$ at $\delta=0$,
\[
 -4v'(0)+6=0,
\]
so $v'(0)=3/2$.
Hence
\begin{equation}\label{eq:app-v-asymptotic}
 v=\frac32\delta+O(\delta^2).
\end{equation}
Using \eqref{eq:app-gap-identity},
\[
 \begin{aligned}
 1-\ell_{\min}(L)
 &=1-h(u_-(L))\\
 &=\frac{v^2}{2-v}\\
 &=\frac98\delta^2+O(\delta^3).
 \end{aligned}
\]
Since $\delta^2=g$,
\begin{equation}\label{eq:app-upper-gap-asymptotic}
 1-\ell_{\min}(L)
 =\frac98g+O(g^{3/2}).
\end{equation}
Therefore,
\[
 \lim_{g\downarrow0}
 \frac{1-\ell_{\min}(1-g)}{g}
 =\frac98.
\]

Combining the two endpoints, the exact acceleration condition
has the asymptotic form
\begin{equation}\label{eq:app-gap-asymptotic-region}
 \frac12+O(\sqrt g)
 <
 \frac{\widehat g}{g}
 <
 \frac98+O(\sqrt g).
\end{equation}
Equivalently, the lower and upper endpoints of the exact
admissible gap-ratio interval converge to $1/2$ and $9/8$,
respectively.

These constants describe the limiting interval.
At any finite gap, classification must use the exact
inequality \eqref{eq:app-exact-gap-ratio}.

\paragraph{Interpretation: gap accuracy versus eigenvalue
accuracy.}
The preceding asymptotics establish that preserving
the stationary acceleration advantage requires
\emph{gap-scale} spectral accuracy.

Because
\[
 \ell-L=g-\widehat g,
\]
the exact estimated-edge tolerance can also be expressed
in terms of the signed estimation error.
In the nearly degenerate regime, its endpoints satisfy
\[
 \begin{aligned}
 \ell_{\min}(L)-L
 &=-\frac18g+O(g^{3/2}),\\
 \ell_{\max}(L)-L
 &=\frac12g+O(g^{3/2}).
 \end{aligned}
\]
Thus the admissible error is of order $g=1-L$.

The interval is asymmetric: to leading order, the allowable
underestimation of $L$ is $g/8$, whereas the allowable
overestimation is $g/2$.
This asymmetry reflects the two distinct limiting modes:
underestimation leaves the dominant transverse mode
insufficiently accelerated, while overestimation increases
the radial oscillation factor.

A small relative eigenvalue error need not meet this
requirement.
For example, consider a sequence of geometries with
$L=1-g$ and estimates $\ell=1-cg$, where $c>0$ is fixed
and $g\downarrow0$.
Then
\[
 \frac{|\ell-L|}{L}
 =\frac{|1-c|g}{1-g}\longrightarrow0
\]
for every fixed $c$.
Nevertheless, the gap ratio is
\[
 \frac{1-\ell}{1-L}=c.
\]
If $c<1/2$ or $c>9/8$, the synthesized design eventually
lies outside the acceleration interval despite its vanishing
relative eigenvalue error.
Conversely, every fixed $c\in(1/2,9/8)$ lies inside the exact
interval for all sufficiently small $g$.

For numerical illustration, at $L=0.99$ the exact estimated-edge
interval is approximately
\[
 0.98877<\ell<0.99474.
\]
All frozen one-edge designs with $\ell\in[0,1)$ remain locally
stable, but only estimates inside this interval preserve a
strict improvement over optimal FGLA.

This distinction provides the mathematical basis for the
spectral-realization diagnostics in
Section~\ref{sec:mechanism}.
An estimator may produce stable parameters while failing to
achieve the accuracy required for acceleration.
The conclusion concerns frozen stationary designs; preserving
the same advantage under adaptive parameter switching requires
additional conditions, as established in
Appendix~\ref{app:switch}.

%% file: appendix/D_ritz.tex
\section{Passive observations and phase-aware Ritz analysis}
\label{app:ritz}

The purpose of this appendix is to distinguish the spectral
information available from passive trajectory observations from
the additional conditions needed for accurate parameter synthesis.
We first establish an information obstruction in the abstract
PSD-contraction class, then analyze the approximation of local
Jacobian actions by nonlinear secants.
Finally, we prove Theorem~\ref{thm:ritz} and connect its
quantitative error bounds to the exact acceleration tolerance.

\paragraph{Information available from passive observations.}
Recall that $N=\U\cap(ic^\star)^{\perp_\R}$ is the transverse
space and that $J|_N$ is a self-adjoint PSD contraction.
Consider an abstract self-adjoint PSD contraction
$A:N\to N$ and a finite collection of observation vectors
$x_1,\ldots,x_m\in N$, where $m$ denotes the number of
observations.
Suppose that the available information consists of the exact
actions
\[
 \mathcal{I}(A)
 =\{(x_j,Ax_j):j=1,\ldots,m\}.
\]
Let
\[
 S_0=\operatorname{span}_{\R}\{x_1,\ldots,x_m\}
\]
be the observation span, and suppose that $S_0\subsetneq N$.
Because $S_0$ is a proper subspace, its orthogonal complement
within $N$,
\[
 S_0^{\perp_N}
 =\{x\in N:\ip{x}{y}=0\ \text{for all }y\in S_0\},
\]
is nontrivial.
Choose a self-adjoint PSD contraction $B:S_0\to S_0$ with
$\norm{B}_2<1$, where $\norm{\cdot}_2$ denotes the induced
Euclidean operator norm.
Let $a_1,a_2$ be distinct scalars satisfying
\[
 \norm{B}_2<a_1<a_2<1.
\]
With respect to the orthogonal decomposition
$N=S_0\oplus S_0^{\perp_N}$, define
\[
 A_1=
 \begin{pmatrix}
 B&0\\
 0&a_1 I_\perp
 \end{pmatrix},
 \qquad
 A_2=
 \begin{pmatrix}
 B&0\\
 0&a_2 I_\perp
 \end{pmatrix},
\]
where $I_\perp$ is the identity on $S_0^{\perp_N}$.
Both operators are self-adjoint PSD contractions.

For every $x\in S_0$,
\[
 A_1x=Bx=A_2x.
\]
Consequently,
\[
 \mathcal{I}(A_1)=\mathcal{I}(A_2),
\]
although
\[
 \lambda_{\max}(A_1)=a_1
 \ne a_2=\lambda_{\max}(A_2).
\]
Thus, the observation map is not injective on the abstract
PSD-contraction class: observations confined to a proper
subspace need not determine even the dominant eigenvalue.

The construction can also be extended to the full space $\U$
by assigning eigenvalue one to the common phase direction
$e=ic^\star/\norm{c^\star}$.
The resulting operators remain indistinguishable on $S_0$
while having different dominant transverse edges.

This obstruction identifies a limitation of passive action
information, not a universal impossibility theorem for
Griffin--Lim spectral estimation.
In particular, it does not establish ambiguity for every
possible collection of observed actions, nor does it require
the two constructed operators to arise as Jacobians of
Griffin--Lim maps with a fixed known STFT operator.
Additional structural information or sufficiently informative
observations may remove the ambiguity.

\paragraph{Approximation of local actions by nonlinear secants.}
We next relate the observed query/image pairs to the local
Jacobian $J=DG(c^\star)|_\U$.
Consider two queries $c_{j-1},c_j\in\U$, aligned with the
same feasible representative $c^\star$.
Each query and its corresponding image must be rotated by
the same phase.
Near the regular solution, the phase equivariance of $G$
ensures that the aligned image remains the image of the
aligned query.
Define
\[
 s_j=c_j-c_{j-1},\qquad
 y_j=G(c_j)-G(c_{j-1}).
\]
For $s_j\ne0$, smoothness of $G$ near $c^\star$ gives
\[
 \begin{aligned}
 y_j
 &=\int_0^1
 DG(c_{j-1}+\tau s_j)[s_j]\,d\tau\\
 &=Js_j+e_j,
 \end{aligned}
\]
where $\tau\in[0,1]$ parametrizes the joining segment and
\begin{equation}\label{eq:app-secant-residual}
 e_j=
 \int_0^1
 \bigl(DG(c_{j-1}+\tau s_j)-J\bigr)[s_j]\,d\tau
\end{equation}
is the secant-action residual.
Here, the derivatives are restricted to $\U$.
If both endpoints belong to a sufficiently small ball of
radius $r>0$ around $c^\star$, the joining segment remains
in that ball.
Define the local derivative variation
\[
 \omega(r)=
 \sup_{\substack{c\in\U\\
                 \norm{c-c^\star}\le r}}
 \norm{DG(c)|_\U-J}_2.
\]
Because all measured magnitudes are nonzero at the regular
solution, $G$ is smooth on a sufficiently small neighborhood,
and continuity of its derivative implies
$\omega(r)\to0$ as $r\downarrow0$.

Equation~\eqref{eq:app-secant-residual} therefore yields
\begin{equation}\label{eq:app-secant-relative}
 \norm{e_j}\le\omega(r)\norm{s_j}.
\end{equation}
In particular,
\[
 \frac{\norm{e_j}}{\norm{s_j}}\longrightarrow0
\]
when both query endpoints approach the same feasible
representative.

Stacking the secants and residuals in real coordinates gives
\[
 S=[s_1,\ldots,s_m],\qquad
 Y=[y_1,\ldots,y_m],\qquad
 E=[e_1,\ldots,e_m],
\]
and hence, the local action model
\[
 Y=JS+E.
\]
Although the individual relative residuals vanish under
the preceding assumptions, this observation alone does not
establish convergence of the Ritz approximation.
The estimator also depends on the conditioning of the
retained secant directions.

\paragraph{Conditioning and rank truncation.}
Let
\[
 S\approx U_s\Sigma V_s^\top
\]
denote the retained singular value decomposition of $S$.
Write
\[
 \Sigma=\operatorname{diag}(\sigma_1,\ldots,\sigma_p),
 \qquad
 \sigma_1\ge\cdots\ge\sigma_p>0,
\]
where $p\ge1$ is the number of retained singular directions.
The retained factors satisfy the exact identity
\begin{equation}\label{eq:app-retained-svd}
 SV_s\Sigma^{-1}=U_s.
\end{equation}
This remains true when smaller singular directions have
been discarded.

Define the conditioned action error
\[
 \epsilon=\norm{EV_s\Sigma^{-1}}_2.
\]
Since $V_s$ has orthonormal columns,
\[
 \epsilon
 \le\frac{\norm{E}_2}{\sigma_p}.
\]
Using \eqref{eq:app-secant-relative} and writing
$\norm{\cdot}_{\mathrm F}$ for the Frobenius norm, we obtain
\[
 \begin{aligned}
 \norm{E}_2
 &\le\norm{E}_{\mathrm F}\\
 &=\left(\sum_{j=1}^m\norm{e_j}^2\right)^{1/2}\\
 &\le\omega(r)
       \left(\sum_{j=1}^m\norm{s_j}^2\right)^{1/2}\\
 &=\omega(r)\norm{S}_{\mathrm F}.
 \end{aligned}
\]
Consequently,
\begin{equation}\label{eq:app-conditioned-action}
 {
 \epsilon\le
 \omega(r)\frac{\norm{S}_{\mathrm F}}{\sigma_p}.
 }
\end{equation}
This bound identifies the precise amplification mechanism:
small nonlinear secant residuals may be magnified by the
inverse of the smallest retained singular value.

For a fixed number of secants, a relative singular-value
cutoff provides a useful sufficient condition.
Suppose the retained singular values satisfy
\[
 \sigma_p\ge\tau_{\mathrm{svd}}\sigma_1,
 \qquad \tau_{\mathrm{svd}}>0,
\]
where $\tau_{\mathrm{svd}}$ is a fixed relative threshold.
Since
\[
 \norm{S}_{\mathrm F}\le\sqrt m\,\sigma_1,
\]
equation~\eqref{eq:app-conditioned-action} gives
\begin{equation}\label{eq:app-relative-cutoff}
 \epsilon\le
 \frac{\sqrt m}{\tau_{\mathrm{svd}}}\,\omega(r).
\end{equation}

Thus, for a bounded number of secants and a fixed positive
relative cutoff, the conditioned action error tends to zero
if all query endpoints in the retained window approach the
same feasible representative and the estimator retains at
least one nonzero singular direction.

This conclusion applies to the nonlinear action residual
in exact arithmetic.
It does not by itself control floating-point perturbations
or guarantee excitation of the dominant transverse mode.
In particular, when the absolute secant scale becomes small,
numerical errors that are not proportional to the secant
length may still affect the estimate.

The implemented Online policy uses a three-secant window
and relative rank truncation.
Its successive phase alignment is intended to reduce
phase leakage, but does not establish that all aligned
queries approach one fixed representative or that their
retained span becomes informative about the dominant
transverse eigenvalue.

\paragraph{Proof of Theorem~\ref{thm:ritz}.}
Let $Q=U_s$, so $Q$ has orthonormal columns, and define
\[
 P=QQ^\top.
\]
Thus $P$ is the orthogonal projector onto the retained
observation subspace.

Let
\[
 e=\frac{ic^\star}{\norm{c^\star}},
 \qquad v\in N,\qquad
 \norm{v}=1,\qquad Jv=Lv.
\]
The vector $e$ is the unit phase direction, satisfying
$Je=e$, and $v$ is a unit dominant transverse eigenvector.

Recall the three error quantities
\[
 \eta=\norm{Pe},\qquad
 \xi=\norm{(I-P)v},\qquad
 \epsilon=\norm{EV_s\Sigma^{-1}}_2.
\]
They measure phase leakage, missing dominant-mode
excitation, and conditioned action error, respectively.

We prove the theorem in three steps.

\smallskip
\noindent\emph{Step 1: Perturbation of the exact Ritz
compression.}
The exact Rayleigh--Ritz compression of $J$ onto
$\operatorname{range}(Q)$ is the symmetric matrix
\[
 H=Q^\top JQ.
\]
Using the local action model $Y=JS+E$ and
\eqref{eq:app-retained-svd}, we obtain
\[
 \begin{aligned}
 Q^\top YV_s\Sigma^{-1}
 &=
 Q^\top(JS+E)V_s\Sigma^{-1}\\
 &=
 Q^\top JQ+Q^\top EV_s\Sigma^{-1}.
 \end{aligned}
\]
Since $H$ is symmetric, symmetrization gives
\begin{equation}\label{eq:app-ritz-decomposition}
 \widehat J_s
 =
 H+
 \operatorname{sym}
 \bigl(Q^\top EV_s\Sigma^{-1}\bigr).
\end{equation}

For any real matrix $B$,
\[
 \norm{\operatorname{sym}(B)}_2
 \le\frac{\norm{B}_2+\norm{B^\top}_2}{2}
 =\norm{B}_2.
\]
Moreover, $\norm{Q^\top}_2=1$.
Therefore,
\[
 \norm{\widehat J_s-H}_2
 \le\norm{EV_s\Sigma^{-1}}_2
 =\epsilon.
\]
Weyl's eigenvalue perturbation inequality now yields
\begin{equation}\label{eq:app-ritz-weyl}
 {
 |\widehat L-\lambda_{\max}(H)|\le\epsilon.
 }
\end{equation}
It remains to bound the largest eigenvalue of the exact
compression $H$.

\smallskip
\noindent\emph{Step 2: Upper bound with phase leakage.}
By the Rayleigh--Ritz variational characterization,
\[
 \lambda_{\max}(H)
 =
 \max_{\substack{x\in\operatorname{range}(Q)\\
                 \norm{x}=1}}
 \ip{x}{Jx}.
\]

For any such unit vector $x$, write its orthogonal
decomposition as
\[
 x=a e+x_N,\qquad
 a=\ip{x}{e},\qquad x_N\in N.
\]
Then
\[
 \norm{x_N}^2=1-a^2.
\]
Because $Je=e$ and $N$ is invariant under the self-adjoint
operator $J$, the cross terms vanish:
\[
 \begin{aligned}
 \ip{x}{Jx}
 &=a^2+\ip{x_N}{Jx_N}\\
 &\le a^2+L\norm{x_N}^2\\
 &=L+(1-L)a^2.
 \end{aligned}
\]

Since $x$ belongs to $\operatorname{range}(Q)$,
we have $Px=x$.
Consequently,
\[
 |a|
 =|\ip{x}{e}|
 =|\ip{x}{Pe}|
 \le\norm{Pe}
 =\eta.
\]
Thus
\[
 \ip{x}{Jx}
 \le L+(1-L)\eta^2.
\]
Maximizing over all unit vectors in the retained subspace
gives
\begin{equation}\label{eq:app-ritz-upper}
 {
 \lambda_{\max}(H)
 \le L+(1-L)\eta^2.
 }
\end{equation}

This inequality quantifies the influence of the neutral
phase direction on the exact Ritz value.
In particular, the possible upward contribution of phase
leakage is controlled by the true gap $g=1-L$.

\smallskip
\noindent\emph{Step 3: Lower bound from dominant-mode
excitation.}
Suppose first that $Pv\ne0$.
Choose the unit vector
\[
 x=\frac{Pv}{\norm{Pv}}
 \in\operatorname{range}(Q).
\]
Since $P$ is an orthogonal projector,
\[
 \begin{aligned}
 \ip{x}{v}
 &=\frac{\ip{Pv}{v}}{\norm{Pv}}\\
 &=\frac{\norm{Pv}^2}{\norm{Pv}}\\
 &=\norm{Pv}.
 \end{aligned}
\]
Furthermore, orthogonality of the projection gives
\[
 \norm{Pv}^2
 =1-\norm{(I-P)v}^2
 =1-\xi^2.
\]

Decompose $x$ into its component along $v$ and its
orthogonal complement:
\[
 x=bv+w,\qquad
 b=\ip{x}{v},\qquad w\perp_\R v.
\]
Using $Jv=Lv$, self-adjointness of $J$, and $J\succeq0$,
we obtain
\[
 \begin{aligned}
 \ip{x}{Jx}
 &=Lb^2+\ip{w}{Jw}\\
 &\ge Lb^2\\
 &=L(1-\xi^2).
 \end{aligned}
\]
Hence
\[
 \lambda_{\max}(H)
 \ge\ip{x}{Jx}
 \ge L(1-\xi^2).
\]

If $Pv=0$, then $\xi=1$ and the same bound reduces to
$\lambda_{\max}(H)\ge0$, which follows from $J\succeq0$.

In either case,
\begin{equation}\label{eq:app-ritz-lower}
 {
 \lambda_{\max}(H)\ge L(1-\xi^2).
 }
\end{equation}

Combining \eqref{eq:app-ritz-weyl},
\eqref{eq:app-ritz-upper}, and
\eqref{eq:app-ritz-lower}, we conclude that
\begin{equation}\label{eq:app-complete-ritz-bound}
 {
 L(1-\xi^2)-\epsilon
 \le\widehat L
 \le L+(1-L)\eta^2+\epsilon.
 }
\end{equation}
Equivalently,
\begin{equation}\label{eq:app-signed-ritz-error}
 {
 -L\xi^2-\epsilon
 \le\widehat L-L
 \le(1-L)\eta^2+\epsilon.
 }
\end{equation}

Therefore, along any sequence of retained observation
subspaces and action models satisfying
\[
 \eta\to0,\qquad \xi\to0,\qquad \epsilon\to0,
\]
the raw Ritz estimates satisfy $\widehat L\to L$.

No limiting invariant observation subspace is required
for this conclusion.
It suffices that the retained subspace asymptotically
captures a dominant transverse direction, excludes the
neutral phase direction, and has accurate conditioned
Jacobian actions.

This completes the proof of Theorem~\ref{thm:ritz}.
\hfill$\square$

\paragraph{Geometric interpretation of the error terms.}
The two-sided estimate \eqref{eq:app-signed-ritz-error}
distinguishes three sources of spectral error.
First, missing excitation can cause underestimation.
The quantity
\[
 \xi=\norm{(I-P)v}
\]
measures how much of a dominant transverse eigenvector
lies outside the retained observation span.
If $\xi$ is large, the observed directions may contain
little information about the slowest local mode.

Second, phase leakage can cause overestimation.
The quantity
\[
 \eta=\norm{Pe}
\]
measures the projection of the neutral phase direction
onto the retained subspace.
Since the phase eigenvalue equals one, while the
dominant transverse eigenvalue satisfies $L<1$,
phase leakage may increase the largest Ritz value beyond
the desired transverse edge.

Third, the conditioned action error $\epsilon$ may
perturb the estimate in either direction.
Its magnitude depends both on the nonlinear secant
residuals and on the conditioning of the retained
singular directions.

These are bounds on possible error contributions,
not an additive decomposition of the realized
estimation error.

The analysis also explains why invariant-subspace
convergence alone is insufficient for identifying the
dominant transverse edge.
If the retained subspace contains the phase direction
$e$ and the action model is exact, then
\[
 \lambda_{\max}(Q^\top JQ)=1,
\]
because $Je=e$ and $J\preceq I$.
This remains true even if the subspace also contains
a dominant transverse eigenvector.

Conversely, an invariant limiting subspace is unnecessary
for recovery of $L$.
The two-sided bound requires only suitable excitation,
phase exclusion, and action accuracy.

\paragraph{Connection to the sharp acceleration tolerance.}
Theorem~\ref{thm:ritz} can be combined directly with
Theorem~\ref{thm:tolerance} to obtain sufficient conditions
for acceleration-preserving spectral estimation.

Recall the exact estimated-edge interval
\[
 \ell_{\min}(L)=h(u_-(L)),\qquad
 \ell_{\max}(L)=h(q_F(L)),
\]
where $h$ and $u_-$ are defined in
Section~\ref{sec:tolerance}.
The strict acceleration condition is
\[
 \ell_{\min}(L)<\ell<\ell_{\max}(L).
\]

Suppose first that the synthesized edge equals the raw
Ritz estimate, $\ell=\widehat L$.
By \eqref{eq:app-signed-ritz-error}, the sufficient
conditions
\begin{equation}\label{eq:app-ritz-acceleration-sufficient}
 {
 \begin{aligned}
 L\xi^2+\epsilon
 &<L-\ell_{\min}(L),\\
 (1-L)\eta^2+\epsilon
 &<\ell_{\max}(L)-L
 \end{aligned}
 }
\end{equation}
ensure that
\[
 \ell_{\min}(L)<\widehat L<\ell_{\max}(L).
\]
Consequently, the synthesized frozen design satisfies
\[
 R(L,q_0(\widehat L))<q_F(L).
\]

These conditions are sufficient, not necessary:
they guarantee that the entire error interval supplied
by Theorem~\ref{thm:ritz} lies inside the exact
acceleration region.

For a general synthesis policy, the edge $\ell$ may
differ from $\widehat L$ because of clipping, a running
envelope, or other postprocessing.
Define the synthesis discrepancy
\[
 b_{\mathrm{syn}}=|\ell-\widehat L|.
\]
Then \eqref{eq:app-signed-ritz-error} implies
\[
 \begin{aligned}
 -L\xi^2-\epsilon-b_{\mathrm{syn}}
 &\le\ell-L\\
 &\le(1-L)\eta^2+\epsilon+b_{\mathrm{syn}}.
 \end{aligned}
\]
Thus the more general sufficient conditions are
\begin{equation}\label{eq:app-synthesis-acceleration}
 \begin{aligned}
 L\xi^2+\epsilon+b_{\mathrm{syn}}
 &<L-\ell_{\min}(L),\\
 (1-L)\eta^2+\epsilon+b_{\mathrm{syn}}
 &<\ell_{\max}(L)-L.
 \end{aligned}
\end{equation}
They guarantee the stationary acceleration advantage
for the synthesized edge, rather than merely for the
raw estimate.

These inequalities reveal why spectral estimation is
particularly demanding near degenerate geometries.
From Appendix~\ref{app:tolerance}, as $g=1-L\downarrow0$,
\[
 \begin{aligned}
 L-\ell_{\min}(L)
 &=\frac18g+O(g^{3/2}),\\
 \ell_{\max}(L)-L
 &=\frac12g+O(g^{3/2}).
 \end{aligned}
\]
Therefore, the sufficient lower-edge condition requires
control of missing excitation and action error at
the gap scale.
For example, a uniform sufficient regime is
\[
 \xi=o(\sqrt g),\qquad
 \eta=o(1),\qquad
 \epsilon=o(g),\qquad
 b_{\mathrm{syn}}=o(g).
\]
In this regime, both error bounds are asymptotically
smaller than the corresponding tolerance margins.

The conditions highlight a distinction between
approximating the dominant eigenvalue and approximating
it accurately enough to preserve acceleration.
They do not assert that the actual Online estimator
satisfies these requirements.

\paragraph{Raw-estimate consistency versus synthesis
consistency.}
Theorem~\ref{thm:ritz} concerns the raw Ritz value
$\widehat L$, whereas the algorithm executes parameters
computed from the synthesized edge $\ell$.

Even if the raw estimates converge to $L$, a running
maximum need not converge to $L$.
To see this, let $\widehat L_k$ denote the raw estimate
at checkpoint $k$, and consider an envelope
\[
 m_k=\max_{1\le j\le k}\widehat L_j
\]
over valid estimates.
If an early estimate satisfies
$\widehat L_{j_0}>L$, then
\[
 m_k\ge\widehat L_{j_0}>L,\qquad k\ge j_0,
\]
even when $\widehat L_k\to L$.

The implemented clipping makes the synthesized edge
bounded, but does not generally remove such persistent
overestimation.
Consequently,
\[
 \widehat L_k\to L
 \quad\not\Rightarrow\quad
 \ell_k\to L.
\]

This distinction is important for interpreting the Online
mechanism audit in Section~\ref{sec:mechanism}.
The raw estimator, its synthesis policy, and the
committed accelerated iteration represent distinct
components of the adaptive algorithm.
Accuracy of one component does not automatically
establish accuracy or acceleration of the others.

Moreover, the stationary tolerance derived above
does not guarantee acceleration under arbitrary
parameter switching.
The additional conditions needed for adaptive
acceleration are established in
Appendix~\ref{app:switch}.

\paragraph{Recovery of a compressed spectrum.}
For completeness, consider the stronger objective of
recovering all eigenvalues of a limiting compression,
rather than only the dominant transverse edge.

Suppose a sequence of retained orthonormal basis
matrices $Q_k$ has fixed column dimension and converges
to an orthonormal basis matrix $Q_\infty$.
Assume also that the corresponding conditioned action
errors satisfy $\epsilon_k\to0$.
Then
\[
 Q_k^\top JQ_k
 \longrightarrow Q_\infty^\top JQ_\infty
\]
in operator norm, and
\eqref{eq:app-ritz-decomposition} gives
\[
 \widehat J_{s,k}
 \longrightarrow Q_\infty^\top JQ_\infty
\]
in operator norm.

By Weyl's inequality, every ordered eigenvalue of
$\widehat J_{s,k}$ converges to the corresponding
eigenvalue of the limiting compression
$Q_\infty^\top JQ_\infty$.

If $\operatorname{range}(Q_\infty)$ is invariant under
$J$, these eigenvalues are precisely the eigenvalues
of $J$ restricted to that subspace.
This recovers the spectrum represented within the
limiting observation span, not eigenvalues associated
with unobserved directions.

Theorem~\ref{thm:ritz} requires substantially less
structure for its specific objective:
recovering the dominant transverse edge through
quantitative control of excitation, phase leakage,
and conditioned action error.

%% file: appendix/E_safeguard.tex
\section{Explicit local safeguard convergence and its limitations}\label{app:safe}
In this appendix write $U=\U$, $d(t)=\dist(t,\Ostar)$, and $g=1-L$.
\begin{lemma}[Quantitative regular tube]\label{lem:PL}
Let $s_{\min}=\min_i s_i$, $R_{\rm loc}=g s_{\min}/12$, $d(c)=\dist(c,\Ostar)$, $f(c)=\tfrac12\norm{|c|-s}^2$. For $d(c)\le R_{\rm loc}$,
\begin{equation}\label{eq:PL}
\frac g4 d(c)^2\le f(c)\le\frac12d(c)^2,\qquad \norm{\nabla_\U f(c)}^2\ge g f(c).
\end{equation}
In the convex ball of radius $s_{\min}/2$ around any orbit representative, $G$ is $2$-Lipschitz and $\nabla_\U f=I-G$ is $1$-Lipschitz.
\end{lemma}
\begin{proof}
Align to a nearest representative so $c=c^\star+z$, $z\in N$, $\norm z=d(c)$. In real coordinates, for $f_i(w)=\tfrac12(|w|-s_i)^2$ and $u=w/|w|$,
\[
\nabla^2f_i(w)=I-\frac{s_i}{|w|}(I-uu^\top).
\]
For $|w-w_i^\star|\le s_i/2$, the scalar factor differs from one by at most $2|w-w_i^\star|/s_i$, and $\norm{u-u_i^\star}\le2|w-w_i^\star|/s_i$. The projector difference is at most twice this last norm. Thus the full restricted Hessian differs from $I-J$ in norm by at most $6\norm z/s_{\min}$. On the radius-$R_{\rm loc}$ ball in $N$ it is at least $(g/2)I$. Strong convexity on this convex slice, applied with the minimizer at zero, yields $f\ge g\norm z^2/4$ and $f\le\norm{\nabla_N f}^2/g$ (complete the square in the strong-convexity inequality). The projected gradient norm is bounded by the full restricted gradient norm. The reverse triangle inequality gives the upper bound on $f$. All statements are phase invariant. On the larger ball $DP_{\mathcal M_s}$ is self-adjoint PSD with norm at most 2. Its compression to $U$ has spectrum in $[0,2]$, hence $\norm{I-DG}\le1$. Integrate derivatives along line segments to get the two Lipschitz bounds.
\end{proof}

\begin{theorem}[Estimator-independent convergence]\label{thm:explicit}
This is the quantitative form of Theorem~\ref{thm:safe}. Consider recomputed-state candidates in the one-edge family (including $u=0$), GLA fallback, block lengths $2\le K\le K_{\max}$, and exact arithmetic. Let $0<\kappa<1$, $0<a\le(1-\kappa)/2$, $\Phi(X)=f(t)+\kappa\norm{t-t^-}^2/2$. Accept a candidate only if $\Phi(X_{k+1})+aD_k^2\le\Phi(X_k)$, where $D_k^2$ is the sum of squared increments in the committed block; otherwise replay GLA. Set
\[
H=\sqrt{82},\quad r_0=R_{\rm loc}/H^{K_{\max}},\quad c_0=\min(g/12,\kappa/4),\quad c_1=1/2+\kappa,
\]
\[
T=c_0r_0^2,\qquad C_g=5/g+\kappa/2,\qquad \theta_g=C_g/(C_g+a).
\]
If at a checkpoint $\dist(X_0,\Xstar)\le r_0$ and $\Phi(X_0)\le T$, all subsequent committed checkpoints remain in this same set and
\begin{equation}\label{eq:rate}
\Phi(X_k)\le\theta_g^k\Phi(X_0),\quad
\dist(X_k,\Xstar)\le\sqrt{c_1/c_0}\,\theta_g^{k/2}\dist(X_0,\Xstar).
\end{equation}
All committed iterates converge to a particular representative in $\Ostar$. The constants are independent of the estimator, parameter changes, and fallback frequency. A sufficient initial-distance condition alone is $\dist(X_0,\Xstar)\le\sqrt{T/c_1}$. At fixed $a,\kappa$, $1-\theta_g=ag/[5+(\kappa/2+a)g]=\Theta(g)$.
\end{theorem}
\begin{proof}
First, every genuine GLA step $t^+=G(t)$ satisfies $f(t)-f(t^+)\ge\norm{t^+-t}^2/2$: use the projection Pythagorean identity with $p=P_{\mathcal M_s}t$ and $t^+=P_Up$, then $f(t^+)\le\norm{t^+-p}^2/2$. Thus $\Phi(t,t^-)-\Phi(t^+,t)\ge(1-\kappa)\norm{t^+-t}^2/2+\kappa\norm{t-t^-}^2/2$. Summation gives exact sufficient decrease for every GLA replay.

For $d(t)\le R_{\rm loc}$ choose a closest $c\in\Ostar$. Then $\dist(X,\Xstar)^2\le3d(t)^2+2\norm{t-t^-}^2$. Lemma~\ref{lem:PL} gives $\Phi\ge c_0\dist(X,\Xstar)^2$. The upper bound $\Phi\le c_1\dist(X,\Xstar)^2$ follows by using a closest common orbit point and $\norm{t-t^-}^2\le2\dist(X,\Xstar)^2$.

For any common representative $c$, write $D=\norm{(t-c,t^--c)}$. In the one-edge family $0\le\alpha\le1/2$, $1\le\gamma\le2$, $\beta=0$. The extrapolation differs from $c$ by at most $2D$. For $D\le R_{\rm loc}$, it remains inside the larger smooth ball of Lemma~\ref{lem:PL}. From \eqref{eq:update}, $\norm{t^+-c}\le D+4(2D)=9D$, and the next pair error is at most $HD$. Starting at distance $r_0$, induction for at most $K_{\max}$ steps about a closest common representative bounds every intermediate pair by $R_{\rm loc}$. This covers rejected trials as well as fallback blocks. The endpoint thus lies within the tube where merit equivalence holds. Exact sufficient decrease and $\Phi\le T$ imply endpoint distance at most $r_0$. Induction proves trapping.

To sharpen the contraction, let $\Delta_j=t_j-t_{j-1}$ inside a committed block. Its last step satisfies $\Delta_K=\gamma[G(t_{K-1}+\alpha\Delta_{K-1})-t_{K-1}]$. The two Lipschitz bounds and parameter bounds yield
\[
\norm{\nabla_\U f(t_K)}\le 2\norm{\Delta_K}+\norm{\Delta_{K-1}}\le\sqrt5 D_k.
\]
Here both increments belong to the same block since $K\ge2$. Hence $\Phi(X_{k+1})\le(5/g+\kappa/2)D_k^2=C_gD_k^2$. Combined with sufficient decrease this gives $\Phi(X_{k+1})\le\theta_g\Phi(X_k)$. Merit equivalence proves \eqref{eq:rate}. All block increments have summable lengths, because $D_k^2\le\Phi(X_k)/a$ and each block length is at most $K_{\max}$. Therefore, the committed sequence is Cauchy and converges to a single representative. The claimed expression for the gap is algebraic.
\end{proof}
\paragraph{Short terminal blocks.} The source truncates its last block to the remaining iteration count. A single final step remains trapped under exact sufficient decrease but need not obey the one-block relative-error contraction. More generally, if arbitrary block lengths $1\le K\le K_{\max}$ are allowed, the final two increments lie in the current and previous blocks, giving $\Phi(X_{k+1})\le C_g(D_k^2+D_{k-1}^2)$ for $k\ge1$. Summing two sufficient-decrease inequalities yields $\Phi(X_{k+1})\le\theta_g\Phi(X_{k-1})$. This is a two-block exponential rate, with the same trapping proof and finite length. The first block merely uses merit nonincrease.

\begin{corollary}[Additive acceptance slack]\label{cor:slack}
Suppose $K\ge2$ and the \emph{true} committed-block inequality is $\Phi_{k+1}+aD_k^2\le\Phi_k+\epsilon_k$. Then, within the tube, $\Phi_{k+1}\le\theta_g(\Phi_k+\epsilon_k)$. If $\epsilon_k\le aT/C_g$ for all $k$, the same local set is invariant. For constant $\epsilon$, $\Phi_k\le\theta_g^k\Phi_0+(C_g/a)\epsilon$; for geometrically vanishing $\epsilon_k$, one obtains a geometric bound by convolution (with a polynomial factor in the equal-rate case). Relative slack $\epsilon_k\le\sigma\Phi_k$ with $\theta_g(1+\sigma)<1$ gives local linear convergence. A fixed absolute tolerance does not guarantee exact convergence.
\end{corollary}
\begin{proof}
Repeat the relative-error argument and sum the scalar recurrence. At $\Phi_k\le T$, $\theta_g(T+\epsilon_k)\le T$ precisely under the sufficient slack bound. The endpoint initially stays in the larger smooth tube by the finite-block Lipschitz bound, so this induction is not circular.
\end{proof}
The implementation tests $\epsilon=10^{-14}\max(1,|\Phi_k|)$ in floating-point arithmetic and commits a GLA replay even if its computed diagnostic fails. The exact fallback proof justifies the idealized exact rule, not a floating-point error bound. The corollary requires a bound on \emph{true} merit slack including numerical errors. Its invariant threshold may be extremely small, particularly near degeneracy. It is not a practical basin-radius estimate or a certification that the code satisfies that threshold on audio.

\subsection{Exact radial rejection obstruction}
\begin{proposition}\label{prop:reject}
For any $u\in(0,1)$, a nonzero radial eigentrajectory $t_j=(1+z_j)c^\star$ with $z_j=(-u)^j z_0$ and $z_{-1}=-z_0/u$ is an exact nonlinear candidate trajectory if $|z_0|$ is sufficiently small. Its checkpoint ratio for every positive block length is
\begin{equation}\label{eq:radial}
\frac{\Phi(X_0)-\Phi(X_K)}{D^2}
=a_{\rm rad}(u):=\frac{1-u^2}{2}\left[\frac1{(1+u)^2}+\frac\kappa{u^2}\right].
\end{equation}
Thus exact checkpoint acceptance on this trajectory occurs if and only if $a\le a_{\rm rad}(u)$. Since $a_{\rm rad}(u)\to0$ as $u\uparrow1$, no fixed positive $a$ guarantees acceptance of all arbitrarily local optimal candidates over regular geometries with $L\uparrow1$.
\end{proposition}
\begin{proof}
For small radial perturbations, extrapolated scalar multiples remain positive, so $G$ returns $c^\star$ exactly. Equation \eqref{eq:update} gives $z_{j+1}=-u z_j$. The merit at $j$ is $\norm{c^\star}^2 z_j^2[1+\kappa(1+u)^2/u^2]/2$, and the squared increment from $j$ to $j+1$ is $\norm{c^\star}^2(1+u)^2 z_j^2$. Subtract consecutive merits and divide by the increment; summation yields \eqref{eq:radial}. For realizability of any $L\in(1/2,1)$, take $c^\star=(1,1,1)$, real orthonormal $p,q$ in its real orthogonal complement, and $w=\sqrt{1-L}p+i\sqrt L q$. Let $U=\operatorname{span}_\C\{c^\star,w\}$, $s=(1,1,1)$. In the real orthonormal horizontal basis $w,iw$ the Jacobian is diagonal with values $L,1-L$, since $P_V=i\operatorname{Im}$ and $p\perp q$. Radial and phase modes give $0,1$, hence regularity. Choose $u=q_0(L)$ and send $L\uparrow1$.
\end{proof}
For $L=1-10^{-8}$, the code's ceiling, $u=q_0(L)\simeq0.999858583643$, $\kappa=0.25$, and $a=10^{-4}$, the threshold is $a_{\rm rad}\simeq7.071818\times10^{-5}<a$. Thus, an exact oracle candidate fails the sufficient-decrease test. A controlled source replay reproduces the rejection through the original checkpoint implementation for a small constructed radial state. This does not prove an infinite sequence of such rejections: a genuine GLA fallback removes the radial error in one step. Nor does it establish that the submitted warm-up reaches this state. It refutes the stronger claim that exact local entry and a correct edge force acceptance of every subsequent candidate.

\subsection{Finite-horizon joint-success certificate}
\begin{theorem}\label{thm:success}
Use Theorem~\ref{thm:explicit}. Define entry as the first committed checkpoint $k_0$ satisfying both $\dist(X_{k_0},\Xstar)\le r_0$ and $\Phi(X_{k_0})\le T$. Given positive absolute target errors $\varepsilon_o,\varepsilon_m$, define
\[
\Phi_{\rm tar}=\min\{g\varepsilon_o^2/4,\varepsilon_m^2/2\}.
\]
If entry occurs, at most
\[
N=\max\left\{0,\left\lceil\frac{\log(\Phi(X_{k_0})/\Phi_{\rm tar})}{-\log\theta_g}\right\rceil\right\}
\]
additional full blocks suffice to attain $d(t)\le\varepsilon_o$ and $\norm{|t|-s}\le\varepsilon_m$ at a checkpoint. If the entry merit is zero, take $N=0$. For fixed $K$, the supplied implementation requires at most $(2K+1)N$ further $G$ evaluations. Exact merit nonincrease preserves these target guarantees at subsequent checkpoints. The local set of Theorem~\ref{thm:explicit} is included in the attraction basin of the desired orbit for every admissible estimator sequence.
\end{theorem}
\begin{proof}
Apply \eqref{eq:rate} after entry. Once $\Phi\le\Phi_{\rm tar}$, \eqref{eq:PL} implies $d(t)^2\le4\Phi/g$, while $\norm{|t|-s}^2=2f(t)\le2\Phi$. The logarithmic bound is the smallest nonnegative integer satisfying the sufficient geometric inequality. Projection accounting includes a rejected trial, fallback, and diagnostic. Basin inclusion follows from local trapping and finite length.
\end{proof}

%% file: appendix/F_switching.tex
\section{Switching and conditional adaptive rate recovery}\label{app:switch}
Write $\ell_-=h(u_-(L))$, $\ell_+=h(q_F(L))$.
\begin{proposition}\label{prop:switch}
Take $L=9/10$, $u_1=5812/10000$, $u_2=6837/10000$. Both frozen quotient radii are below $q_F(L)$. But repeating the two blocks $M_L(u_1)^8,M_L(u_2)^8$ gives a per-step modal rate strictly above $q_F(L)$.
\end{proposition}
\begin{proof}
The following certificate uses only rational arithmetic. With $r=68371/100000<q_F(L)$, the strict radius-$r$ Jury inequalities hold at both endpoints for both choices of $u$ (the smallest of the three positive Jury slacks exceeds $6/10^6$). The radial and phase roots are below $r$. Define $P=M_L(u_2)^8M_L(u_1)^8$ using the coefficients in Section~\ref{sec:tolerance}. Direct rational multiplication gives
\[
-0.002579561<\operatorname{tr}P<-0.002579560,\quad
2.99408\cdot10^{-7}<\det P<2.99409\cdot10^{-7}.
\]
At $x=-(685/1000)^{16}$ these bounds give $x^2-(\operatorname{tr}P)x+\det P<0$ (the exact value lies between $-2.403\cdot10^{-7}$ and $-2.402\cdot10^{-7}$). The accompanying verification script checks these signs using exact fractions. Hence one real eigenvalue of $P$ is below $x$ and $\rho(P)^{1/16}>0.685>q_F(L)$. Numerically, the switched factor is $0.686923661$, while the frozen factors are $0.683649792$ and $0.683700000$. The mode $L$ is realizable in a regular complex-linear magnitude problem; e.g., use the construction in Appendix~\ref{app:safe} with this $L$. This is a counterexample to unrestricted candidate switching, not a claim that a running-envelope or accepted-block trajectory realizes this schedule.
\end{proof}

\begin{theorem}\label{thm:dwell}
Let $I\Subset(u_-(L),q_F(L))$ be compact. Define
\[
r=\max_{u\in I}R(L,u)<q_F(L),\qquad B=\max_{\lambda\in[0,L],u\in I}\norm{M_\lambda(u)}_2.
\]
Choose $r<\bar q<q_F(L)$. For all sufficiently large integers $K$,
\begin{equation}\label{eq:dwell}
Kr^{K-1}B+(K-1)r^K\le\bar q^K.
\end{equation}
If each candidate block holds its parameters fixed and satisfies \eqref{eq:dwell}, arbitrary concatenations of these blocks have a linearized root-rate upper bound $\bar q$ at block boundaries. If block lengths are also bounded above, the nonlinear quotient maps are uniformly locally convergent, with rate at most any prescribed $q'\in(\bar q,q_F(L))$. The result concerns committed candidate-only sequences.
\end{theorem}
\begin{proof}
If roots $r_1,r_2$ of a companion polynomial are in the disk of radius $r$, Cayley--Hamilton gives $M^K=h_{K-1}M-C h_{K-2}I$ for $K\ge2$, where $h_j=\sum_{i=0}^j r_1^{j-i}r_2^i$. Thus $\norm{M^K}\le Kr^{K-1}B+(K-1)r^K$. The ratio to $\bar q^K$ tends to zero. The fixed transverse modal basis and scalar phase quotient root $d_u\le r$ give the same bound for the quotient block in a fixed norm. Multiply the bounds. For bounded block lengths, the family of block maps has uniformly bounded local Taylor remainders in a common slice. A sufficiently small ball therefore gives contraction by $(q')^K$ for each block. Bounded intermediate maps give convergence of the whole trajectory. No diagonalizability of individual companion matrices is used.
\end{proof}
\paragraph{Source versus stored-state indexing.} A stored-extrapolate formulation uses current $\gamma_n$ with previous $\alpha_{n-1},\beta_{n-1}$ in the extrapolates. The supplied source \texttt{\_one\_step} instead recomputes both extrapolates with the block parameters, so the preceding products are exact linearizations of that source. With stored extrapolates, the first step at a parameter boundary is a mixed companion, uniformly bounded by some $H_{\rm tr}$ on compact parameter sets. A sufficient replacement for \eqref{eq:dwell} is $H_{\rm tr}[(K-1)r^{K-2}B+(K-2)r^{K-1}]\le\bar q^K$ for $K\ge2$. GLA fallback must reset/recompute extrapolates to be a genuine GLA block. Our implementation uses recomputation as in Section~\ref{sec:setup}. Neither bound certifies $K=8$ automatically.

\subsection{Actual envelope policy and fallback density}
\begin{theorem}\label{thm:envelope}
Assume exact local checkpoint convergence (Theorem~\ref{thm:safe}), fixed block length $K\ge2$, and finite running-envelope observations. Once initialized, the candidate synthesized edge is a clipped nondecreasing sequence with fixed bias, margin, and ceiling $\ell_{\rm cap}<1$, and converges to $\ell_\infty$. Assume $\ell_\infty\in(\ell_-,\ell_+)$. Put $R_\infty=R(L,q_0(\ell_\infty))$. For every $R_\infty<r<q_F(L)$, there exists a common equivalent quotient norm in which every sufficiently late candidate block has factor at most $r^K$. Let $b\ge r^K$ be a bound for the GLA block in that norm, with a strict margin for the nonlinear remainder, and $h=b^{1/K}$. If the limsup proportion of committed GLA blocks is at most $p$, then
\[
\limsup_{n\to\infty}\dist(X_n,\Xstar)^{1/n}\le r^{1-p}h^p.
\]
In particular the rate is below $q_F$ if $h>r$ and $p<\log(q_F/r)/\log(h/r)$. If $h=r$, this is automatic. For zero-density GLA blocks, the rate is at most $R_\infty$, and if $\ell_\infty=L$ it is at most the exact optimal $q_0(L)$.
\end{theorem}
\begin{proof}
Monotonicity and clipping give candidate-edge convergence, not consistency. The candidate parameter map is continuous. The limiting quotient one-step derivative $A_\infty$ has radius $R_\infty$. For $r_0\in(R_\infty,r)$ one may construct the positive definite matrix $P=\sum_{j\ge0}r_0^{-2j}(A_\infty^j)^\top A_\infty^j$, which converges and gives induced norm at most $r_0$. Convergence of candidate derivatives and the uniform local Taylor remainder yield the asserted late block contraction, since the trajectory converges by the exact safeguard theorem. The GLA derivative has finite block norm in this same norm, and a strict upper margin bounds the nonlinear block sufficiently late. If $F_m$ of $m$ committed blocks use GLA, multiplication yields $\norm{e_m}_P\le C(r^K)^{m-F_m}b^{F_m}$. Take logarithms and divide by $mK$. Since $h\ge r$, the limsup frequency gives the claimed upper bound. Bounded intermediate maps extend it to all committed steps. For zero density, let $r\downarrow R_\infty$; each choice has its own finite $h$. Equivalence of norms preserves root rates.
\end{proof}
\noindent The source \texttt{run\_online\_policy} retains its edge state on a rejected Ritz estimate. The other runner, \texttt{run\_safeguarded\_online}, can use a safe GLA proposal when no admissible estimate is available; count such committed blocks as GLA as well. A transient overshoot, bias or clipping can place the limiting edge outside the tolerance interval. Fallback density is a condition, not established for the historical trajectories. If no estimate ever exists, the policy is GLA, not an accelerated candidate.

\begin{corollary}\label{cor:calls}
For the supplied block implementation, each accepted proposal costs $K+1$ calls of $G$ (the extra call is the restricted-merit-gradient diagnostic); a rejected trial and GLA replay cost $2K+1$. With bounded initial warm-up and GLA fraction at most $p$, total calls per committed step have limsup at most $\chi=1+p+1/K$. If $Q=r^{1-p}h^p<1$, the root-rate upper bound at committed checkpoints indexed by cumulative $G$ calls is $Q^{1/\chi}$. Strict improvement over a one-call-per-iteration optimal FGLA is certified if
\[
(1-p)\log r+p\log h<(1+p+1/K)\log q_F.
\]
\end{corollary}
\begin{proof}
Each rejected trial is counted as additional work, and its fallback contributes to the GLA count. Thus, work through $m$ full blocks is at most $m(K+1)+KF_m$ plus finite warm-up. Divide the logarithmic contraction estimate by work, using $Q<1$. Between checkpoints, the best committed state can be retained; bounded extra work per block has no effect on the limsup exponent. No timing statement follows from this count.
\end{proof}

%% file: appendix/G_general.tex
\section{General two-edge theorem and transfer beyond Griffin--Lim}\label{app:general}
The general full-interval result from the original analysis remains valid for other PSD fixed-point maps. It does not imply a positive lower edge for unmodified Griffin--Lim.
\begin{theorem}\label{thm:general}
Let $F$ be a continuously differentiable map on a finite-dimensional real Hilbert space with fixed point $x^\star$ and self-adjoint derivative with actual spectral endpoints $0\le m<L<1$. Replace $G$ by $F$ in \eqref{eq:update}. Set $D=L-m$ and $B=3L+m-L^2-3Lm$. The exact minimax radius in the stated stationary AGLA family is
\[q_\star=\frac{B-\sqrt{B^2-4LD^2}}{2D},\quad \beta=0,\quad \gamma=\frac{(1-q_\star)^2}{1-L},\quad \alpha=\frac{q_\star^2}{L\gamma}.\]
The parameters are unique, $q_\star<q_F(L)$, and the local nonlinear root-rate upper bound is $q_\star$. At fixed $L$, $q_\star=D/[4(1-L)]+O(D^2)$ as $D\downarrow0$. For $m>0$, $q_\star<q_0(L)$.
\end{theorem}
\begin{proof}
Self-adjointness gives the same modal decomposition and affine Jury constraints as in Appendix~\ref{app:minimax}. With $s_\lambda=A_\lambda-C_\lambda=1-\gamma(1-\lambda)$, the upper-edge minus constraint gives $\gamma\ge(1-q)^2/(1-L)$. Designs with $\gamma\le1$ have $q\ge q_F$. Otherwise write $C_\lambda=c+d\lambda$, $c=(1-\gamma)\beta\le0$, $d=\gamma\alpha\ge0$. Since $C_L\le q^2$, $C_m\le(m/L)q^2$. The plus Jury inequality at $m$ then gives
\[
0\le q^2+q\left[1-\frac{(1-m)(1-q)^2}{1-L}\right]+(1+q)\frac mL q^2
=-\frac q{L(1-L)}(Dq^2-Bq+LD).
\]
The quadratic $P(q)=Dq^2-Bq+LD$ is positive at zero and negative at $q_F$, since $P(q_F)=-(1-L)(L+3m)q_F$. The smaller root is positive and smaller than $q_F$, proving the lower bound for every design (zero radius is excluded by taking positive radii to zero). At the displayed parameters, $C_\lambda=q_\star^2\lambda/L$, and $P(q_\star)=0$ implies endpoint polynomials $(r-q_\star)^2$ and $(r+q_\star)(r+(m/L)q_\star)$. Both satisfy the radius conditions, with equality at the endpoints; hence the bound is attained. Equality in both upper estimates of $s_m,C_m$ forces the displayed relaxation and $c=0$ because $m<L$, hence $\beta=0$ and $C_L=q_\star^2$; uniqueness follows. For $m>0$, at $q_0$ the quadratic is smaller than its value at $m=0$ by $m[q_0^2+(1-3L)q_0+L]$. The bracket is positive: using $L=h(q_0)$ it equals $4q_0(1-q_0)^2/(1+q_0)$. Thus the smaller root is strictly below $q_0$. Finally, $B=4L(1-L)+O(D)$, and rationalizing the smaller root yields the stated expansion. Differentiability and an equivalent norm give local convergence to the fixed point at every factor greater than $q_\star$, hence the root-rate upper bound. No phase quotient is needed for this isolated fixed point.
\end{proof}
\paragraph{Non-STFT example.} In $\R^4$, let $U=\operatorname{span}(e_1,e_2)$ and $V=\operatorname{span}(\sqrt m e_1+\sqrt{1-m}e_3,\sqrt L e_2+\sqrt{1-L}e_4)$. On $U$, $P_U P_V=\operatorname{diag}(m,L)$. This verifies the general theorem in a linear projection model where $m>0$ is realizable. Table~\ref{tab:transfer} gives direct companion-radius checks. More generally, an affine subspace and a smooth manifold with an isolated, tangent-regular intersection give a PSD projector compression. The minimax result transfers to their local linearization. It does not cover arbitrary nonnormal Jacobians or imply the same safeguard analysis for all fixed-point maps; the latter requires a descent merit, local gradient bound and fallback.
\begin{table}[h]\centering\small
\caption{Controlled non-STFT example: exact two-edge factor and radius of the one-edge design on the same two eigenvalues.}\label{tab:transfer}
\begin{tabular}{ccc}\toprule
$[m,L]$&Two-edge&One-edge\\\midrule
$[0.20,0.80]$&0.384151&0.459688\\
$[0.45,0.85]$&0.342380&0.522166\\
$[0.70,0.95]$&0.437230&0.707786\\
$[0.90,0.99]$&0.525276&0.863490\\\bottomrule
\end{tabular}\end{table}

%% file: appendix/H_experiments.tex
\section{Experimental protocol and supplementary evidence}\label{app:protocol}
\subsection{Frozen inputs, spectral procedures and initialization}
We use the 12 manifest-locked MUSAN sources (four music, four noise, four speech) from the earlier replay population. The selected source IDs, original excerpt offsets, RMS values, source SHA256 and decoded PCM SHA256 are included with the experimental code in \texttt{inputs/manifest.json} and \texttt{inputs/prior\_audit.json}. Audio is decoded as float64, averaged to mono, resampled to 16 kHz by polyphase resampling, centered by its full-signal mean, cropped to the historical 4,096-sample excerpt, and divided by its Euclidean norm. Files shorter than the requested excerpt or with mismatched hashes/metadata are not silently replaced. The analysis uses full-complex periodic STFT, unnormalized FFT, windows $w_j=\exp[-(j-(F-1)/2)^2/(2(F/6)^2)]$ (Gaussian, $F=256$, hop 32) and $w_j=(1-\cos(2\pi j/F))/2$ (Hann, $F=512$, hop 128). With periodic indexing, the frame operator is diagonal, and $P_\U=T(T^*T)^{-1}T^*$. Signals are reconstructed in the complex-linear consistency space even though reference audio is real.

For the spectral experiment, write $D=T^*T$, $Q=T D^{-1/2}$ and $u=c^\star/|c^\star|$ coordinatewise. The frame-whitened map $Q$ is a complex isometry. Real coordinates of the horizontal space exclude $Q^*c^\star$ and $iQ^*c^\star$. The two independent operator implementations compute the largest eigenvalue of the compressed $Q^*P_V Q$ and the smallest eigenvalue of the compressed normal Gram $B^*B$, where $Bh=\Re(\bar u\odot Qh)$ is real-linear. Since $P_V+P_{V^\perp}=I$, the two exact gaps agree. The eigensolver residuals and phase leakage are retained; a small residual alone does not prove that the eigenvalue is the largest. We flag a gap-relative disagreement above $10^{-3}$ without removing the geometry. All 24 geometries resolve numerically in both runs. The primary run and independent CPU replication use the same source/profile keys. Their maximum Jacobian residuals are $6.64\times10^{-12}$, and the maximum gap-relative discrepancies against the prior frozen spectra are $1.08\times10^{-7}$ and $1.53\times10^{-7}$ (rounded upward), respectively.

\paragraph{Practical initialization.} Set $R=\norm{c^\star}=\norm{s}$ and $t_{-1}=t_0$. For each source/profile/setting, draw seeded complex Gaussian signal noise and map it through $T$ to $d$. A transverse start subtracts the real phase component $ic^\star\ip{ic^\star}{d}/R^2$ and uses $t_0=c^\star+\epsilon R d/\norm d$ with $\epsilon\in\{0.001,0.01,0.05\}$. Signal noise uses the same formula at $\epsilon=0.1$ without phase subtraction. Phase jitter uses $P_\U(c^\star\odot e^{i\sigma\omega})$, where $\omega$ has independent standard normal entries and $\sigma\in\{0.05,0.15,0.30\}$. Random phase uses $P_\U(s\odot e^{i\omega})$ with independent uniform phases on $[-\pi,\pi]$. The seed is the first eight hex digits of SHA256 of the string \texttt{source\_id|profile|kind|seed|REBFINAL}; seed index is zero. All methods and budget modes share the exact same initial state on each key. Each of the six historical starts is equally represented. Signal-noise and random-phase results are separate.

\paragraph{Controlled initialization.} Local-oracle experiments use the numerically computed upper and lower horizontal eigenvectors, the radial direction, and mixed random transverse directions. Each perturbation has norm $\epsilon R$, with $\epsilon\in\{10^{-2},10^{-4},10^{-6},10^{-8}\}$, and zero initial momentum. The original local grid includes five mixed seeds and one of each special direction for each scale and geometry. Six methods (GLA, optimal FGLA, one-edge AGLA, normalized AGLA, normalized heavy-ball oracle, and Chebyshev oracle) yield 4,608 trajectories. The main comparison uses only the first three original algorithms; the remaining methods are exploratory controls, not parts of Online. We evaluate $e(t)$, magnitude residual, and the normalized common-phase pair distance
\[e_X(t,t^-)=\frac{\min_\phi (\norm{t-e^{i\phi}c^\star}^2+\norm{t^--e^{i\phi}c^\star}^2)^{1/2}}{\sqrt2 R}.\]
For a single-mode replay the predicted pair error is $e_0\sqrt{(h_n^2+h_{n-1}^2)/2}$, with $h_n$ the scalar recurrence for $z_0=1,z_{-1}=1$. We compare actual values rather than fitting a contraction window. The finite-horizon oracle comparison is distinct from the adaptive benchmark; the oracle sees reference geometry unavailable to Online.

\subsection{Mismatch and local-rate diagnostics}
Each K2 run evaluates gap ratios $\zeta=(1-\ell)/g\in\{0.25,0.5,0.75,1,1.10,1.125,1.25,1.5,2\}$, the exact two tolerance endpoints, and optimal FGLA. Both upper and radial directions use a scale of $10^{-6}$. We log at 1, 2, 10, 30, 90, 180, 360, 720, and 1,440 calls. The theoretical classifications per run are 144 strict-advantage, 288 outside, 96 boundary, and 48 baseline trajectories. They are calculated from the theorem, not from fitted empirical slopes. We preserve the predeclared numerical-floor flag when either predicted or measured pair error is below $10^{-12}$ (372/5,184 records per run). Table~\ref{tab:mismatch} reports all other errors, and an additional sensitivity stratification without redefining the floor. Large relative discrepancies appear only at very small states; higher-precision replay would be needed to isolate their cause. The zero-momentum upper-mode oracle comparison also has one exception at perturbation $10^{-2}$ on the Hann profile of \texttt{noise-free-sound-0775.wav}; at 360 calls AGLA has orbit error 0.016531 versus 0.001178 for FGLA. No exception is discarded.
\begin{table}[ht]\centering\small
\caption{K2 nonlinear pair-error versus exact modal prediction, same 24 geometries in each run.}\label{tab:mismatch}
\begin{tabular}{lrr}\toprule
Diagnostic & HPC primary & CPU replication\\\midrule
Non-floor checkpoints & 4,812 & 4,812\\
Upper median relative error & $7.00\,10^{-9}$ & $6.50\,10^{-9}$\\
Radial median relative error & $1.07\,10^{-10}$ & $1.07\,10^{-10}$\\
Maximum relative error & 0.713\% & 2.498\%\\
Maximum absolute error & $1.32\,10^{-11}$ & $1.73\,10^{-11}$\\
Relative error $>10^{-3}$ & 26 & 30\\
Max relative error, predicted $\ge10^{-10}$ ($n=4653$)&0.0841\%&0.0689\%\\\bottomrule
\end{tabular}\end{table}

\begin{table}[ht]\centering\small
\caption{Joint successes at 1,440 calls in the earlier local-oracle grid (96 starts per special direction, 480 mixed). These are not minimax-rate estimates.}\label{tab:directions}
\begin{tabular}{lrrrr}\toprule
Method&Upper&Lower&Radial&Mixed\\\midrule
GLA&0&96&96&432\\
Optimal FGLA&71&95&96&415\\
One-edge AGLA&75&79&81&392\\
Normalized AGLA&75&79&96&391\\
Normalized HB oracle&71&41&96&204\\
Chebyshev oracle&86&78&96&252\\\bottomrule
\end{tabular}\end{table}
Normalization removes a purely radial initialization before the first update, so radial successes of normalized methods are not evidence for faster iterative contraction. The other directions show why the minimax hierarchy is not an average-case finite-horizon dominance theorem.

\subsection{Original Online implementation and fair computational budgets}
All methods are implemented in the same complex128 PyTorch periodic-STFT backend. In the adaptive comparison, FGLA uses momentum 0.95; tuned AGLA uses $(0.8,1,1.1)$; NAGLA H2 \citep{cicognani2026gradient} uses $\alpha_n=n/(n+3)$ with zero initial momentum; RestartNAG applies the adaptive restart of \citet{odonoghue2015restart} to NAGLA H2, using the same schedule with age reset for the next iteration when $\Re\langle c-t^+,t^+-t\rangle>0$. Here $\alpha_n$ multiplies $t_n-t_{n-1}$, $n\ge0$; since the momentum index in~\citet{cicognani2026gradient} is shifted by one, our H2 schedule is their $H=3$. All have one $G$ call per step. The oracle one-edge method uses the frozen numerical edge and no estimation or safeguard. It is a diagnostic, not deployable. Online uses current-parameter recomputation and the direct real SVD in Section~\ref{sec:online}; the three retained secants use four query/image pairs. Nonfinite or unavailable estimates do not create a new edge. When an estimate is unavailable, reuse the previous envelope if any; otherwise propose GLA. The candidate is simulated from a saved pair, with rejected query/image pairs discarded. A GLA replay is committed on rejection; it is justified by the exact descent proof. The code nevertheless allows its numerical diagnostic to be logged even if it fails. The diagnostic is an additional $G$ evaluation at the committed endpoint. The envelope updates at synthesis, independently of subsequent acceptance. The NoFallback variant commits the candidate even when descent rejects it; Raw replaces the running maximum by the latest available estimate; Gram0C is an instrumented historical-style Gram compression variant (not a claim of bit-exact historical implementation reproduction). No phase-deflation enhancement, cap change, parameter retuning, or extra algorithm is introduced into the original method.

\paragraph{Tuning.} Frozen settings derive from the 55-file validation sweep in EXP-0C, disjoint by filename and source hash from its 202-file replay; that sweep evaluates 19 configurations with 220 starts each. Its best FGLA, NAGLA, and AGLA settings are 0.95, H2, and $(0.8,1,1.1)$, respectively. The 202 replay population was reused in earlier development; the 12-file final replay is a subset of historical sources, not an independent confirmatory set. We do not imply exhaustive tuning across all possible schedules or thresholds. All methods preserve the same initialization and primary success criterion, rather than retuning success thresholds. RestartNAG is an additional inexpensive comparator.

\paragraph{Budget boundaries.} Every method is allowed to complete the requested horizon. We log the initial state and atomic checkpoints (12 steps initially, then eight, with a possible terminal remainder), counting the actual calls for all trials, replays, and diagnostics. At a cap, we report the last fully committed checkpoint within it, not an interpolated point or a partial rejected trial. A baseline can therefore have an unused remainder smaller than an atomic group; this is the stated checkpoint comparison, not unrestricted per-iteration stopping. Time uses summed synchronized solver-group elapsed times, including SVD, checking, rollback, and diagnostic calls; evaluation and serialization are excluded and separately logged as instrumented time. FFT warm-up outside the budget is common. The within-key method order is seeded/shuffled. In the calls experiment, the committed horizon is 2,884 steps to reach the largest cap for all methods; in the wall experiment, the stopping rule is time, with a high safety limit (100,000 steps) never reached before the time cap. No success-based early termination. We retain explicit failure records and do not substitute another case. There are zero recorded numerical failures in this delivery. Each mode has 1,920 trajectories ($192$ keys $\times10$ methods), and every budget record is verified against the corresponding full trace.

\paragraph{Statistics.} For a paired comparison, let $d_i$ be the difference of binary joint success labels for one key. Report the mean difference in percentage points, positive/negative discordant pairs (rescues/losses), and percentile intervals from 10,000 resamples of complete audio-file clusters, with replacement. Each cluster contains both profiles, and all starts in its population. Results are exploratory, with no multiplicity correction; we keep the predeclared 360-call and 200-ms comparisons prominent. Table~\ref{tab:fullbudget} gives the ten-method outcomes. At 200 ms, including instrumented overhead, historical successes are 90/144 for Online, 105/144 for NAGLA H2, and 104/144 for RestartNAG; all three achieve 7/24 on signal-noise starts. At 1 s, the noisy-start Online advantage remains 11 versus 7/24. For a fixed step horizon, the oracle root factor is a separate measure, not a success probability. In particular, at 360 calls GLA and FGLA can eliminate radial error immediately, whereas the oracle AGLA may retain it.
\begin{table}[ht]\centering\small
\caption{All methods, joint successes at matched primary caps and longer horizons. Historical $n=144$, signal noise $n=24$, random phase $n=24$. Values from audited raw budgets.}\label{tab:fullbudget}
\input{figures/full_budget_table.tex}
\end{table}
\paragraph{Secondary replay.} On the earlier 202-file EXP-0C population (2,424 paired starts per method, 360 committed steps), Online has 614 joint successes (25.33\%) versus 557 (22.98\%) for tuned NAGLA, gaining 2.35 points, audio-file cluster CI $[1.36,3.38]$; median costs are 404 versus 360 calls and 196.71 versus 57.72 ms. This backend used Gram Ritz and is not the same numerical implementation as the direct-SVD final run. Its validation ablation found identical Full and NoFallback success labels on all 220 starts, so we do not infer a universal rollback benefit. On a small external TIMIT pilot, canonical utterance deduplication gives 16 utterances from eight speakers (192 paired starts), Online 23 and NAGLA 20 successes at the same committed horizon. The original duplicate path variants are not independent utterances; this pilot is limited cross-corpus evidence, not a large independent confirmation. The final benchmark is the primary efficiency comparison.

\subsection{Mechanism and evidence limitations}
The reference spectral edge is used only for diagnostics and oracle comparators. It is not an input to Online synthesis. A candidate's membership in the stationary acceleration interval is evaluated at its logged synthesized edge, regardless of candidate rejection. In full call-mode original Online traces (359 blocks per trajectory), counts below/equal the lower, inside, and above/equal the upper tolerance boundary are 10,428, 23,111, and 35,389. Of the last group, 35,042 are at the ceiling. At 2,880 actual calls, 19,872 of 60,059 completed blocks are compatible; at 360 calls, it is 99 of 7,072. The proximity diagnostic is $e_X\le10^{-6}$; 75/192 trajectories ever reach it in calls mode, 67/192 in wall mode. The stricter theoretical-tube proxy is satisfied by none. In the full call traces, there are 1,170 fallbacks, only eight in proximity blocks; no logged candidate in the strict tolerance interval is rejected. These are finite-run descriptive statistics, not a proof of eventual acceptance or zero asymptotic fallback density. Repeated blocks are dependent, and the proximity subset is endogenous. We do not claim ceiling exposure is the sole cause of failures.

The acceptance tolerance is important: 11,151/68,928 calls-mode and 6,315/54,791 wall-mode committed blocks have negative exact slack; no block violates the implemented tolerant rule. The maximum absolute negative slack is approximately $9.97\times10^{-15}$. In calls mode, 4,044 such blocks start with merit above $10^{-8}$, and the maximum starting merit is 0.445. Hence one cannot interpret all negative slacks as orbit-floor effects. This is consistent with a perturbation analysis, not a guarantee of exact descent in floating arithmetic.

\paragraph{Audit and reproducibility.} The raw delivery contains 11,520 call-cap and 9,600 time-cap rows, with 693,120 and 1,022,758 recorded state checkpoints, respectively. Independent raw verification confirms no duplicate/missing keys, paired initial hashes, success arithmetic, projection accounting, exact budget selection, and reproducible cluster-bootstrap tables. Source/configuration and input checksums agree with the frozen package; 16 CUDA parity cases pass, but this is finite-horizon parity, not bit-exact long-run identity. K1/K2 primary and CPU-replication raw ledgers are complete and their recurrence predictions independently recomputed. The verification checks recorded traces; the audit itself does not rerun the GPU or regenerate the corpus waveforms. Historical figure discrepancies and 58 flagged spectral cases could not be reconstructed from available metadata; we do not assign them a specific cause. Their replacement comparison uses fully specified geometries. The replication bundle contains code, input manifests, audit scripts, and aggregate data. The larger raw ledger archive and public corpus are separate from the manuscript source; file hashes and regeneration instructions are included. All negative results and numerical limitations are retained.

%% file: figures/full_budget_table.tex
\begin{tabular}{lrrrrrrrrrr}\toprule
&\multicolumn{4}{c}{Historical}&\multicolumn{4}{c}{Signal noise}&\multicolumn{2}{c}{Random}\\
Method&360&2880&.2s&1s&360&2880&.2s&1s&2880&1s\\\midrule
Online&84&117&95&117&3&11&9&11&1&1\\
NAGLA H2&76&116&109&119&7&7&7&7&0&0\\
RestartNAG&85&116&107&116&7&7&7&7&0&0\\
FGLA 0.95&65&96&84&102&2&5&5&5&0&0\\
Tuned AGLA&38&78&58&84&0&4&1&5&0&0\\
One-edge oracle&30&83&65&91&0&1&0&1&0&0\\
NoFallback&78&110&87&108&0&4&3&3&0&0\\
Raw Ritz&83&116&94&116&4&10&9&10&0&0\\
Gram0C-style&83&116&97&116&4&10&9&10&0&0\\
GLA&23&54&42&67&0&0&0&2&0&0\\
\bottomrule\end{tabular}